\documentclass[11pt]{amsart}
\usepackage{amsmath,amssymb,microtype,enumerate}
\newtheorem{theorem}{Theorem}[section]
\newtheorem{proposition}[theorem]{Proposition}
\newtheorem{lemma}[theorem]{Lemma}

\theoremstyle{definition}

\theoremstyle{remark}

\newcommand{\fo}{\mathfrak{o}}

\newcommand{\fs}{\mathfrak{s}}

\newcommand{\nc}{\newcommand}
\nc{\on}{\operatorname}

\newcommand{\p}{\partial}
\newcommand{\gd}{\nabla}
\newcommand{\lp}{\Delta}

\newcommand{\bR}{\mathbb R}

\newcommand{\cL}{\mathcal L}
\newcommand{\la}{\langle}
\newcommand{\rg}{\rangle}
\newcommand{\ve}{\varepsilon}
\title[Uniqueness of the BDG Graph]{Uniqueness of the Bombieri--De Giorgi--Giusti Solution}
\date{\today}
\author{Yipeng Wang}
\address{Department of Mathematics, Princeton University, Princeton, NJ 08544, USA}
\email{yipeng.wang@princeton.edu}

\thanks{The author thanks Professor Simon Brendle for many fruitful discussions and for pointing out connections between this problem and the work in \cite{BrendleRicci,BC}. The author also thanks Professor G\'abor Sz\'ekelyhidi for his interest in this work and for putting the author in touch with Du, Su, Wang, Yang and Zhao.}

\begin{document}
\begin{abstract}
    We show that up to translation, dilation, and reflection, the Bombieri--De Giorgi--Giusti graph is the unique entire minimal graph with a multiplicity one blow down to the Simons cone times a line.
\end{abstract}
\maketitle
\section{Introduction}
The minimal surface equation is one of the most important nonlinear partial differential equations in geometry. The classical problem of Bernstein asks whether every entire solution of the minimal surface equation over $\bR^n$ is affine. The work of Bernstein, Fleming, De Giorgi, Almgren, and Simons gives an affirmative answer in dimensions $n\leq 7$ \cite{Bernstein,Fleming,DeGiorgi,Almgren,Simons}. The proof uses Simons's theorem that every area-minimizing hypercone in $\bR^n$ is flat when
$n\leq 7$.

Bernstein's theorem fails for dimension $n\geq 8$. For an integer $m\geq 4$, let \(\mathbf C_0=\{x\in\bR^{2m}:\sum_{i=1}^m x_i^2=\sum_{i=m+1}^{2m}x_i^2\}\) be the Simons cone. Bombieri, De Giorgi, and Giusti proved that $\mathbf C_0$ is area-minimizing and constructed a nonaffine entire solution $u_{\on{BDG}}$ on $\bR^{2m}$ \cite[Section~IV]{BDG}. The solution is invariant under $O(m)\times O(m)$, and its zero level set is $\mathbf C_0$. Along rays outside $\mathbf C_0$, $|u_{\on{BDG}}(x)|$ grows like $|x|^{1-\gamma_0}$, where $-2\leq\gamma_0<-1$ depends only on $m$ (see Section~\ref{sec:prelim} for the precise definition). The graph of $u_{\on{BDG}}$ has a multiplicity one tangent cone $\mathbf C=\mathbf C_0\times\bR$ at infinity. Simon later constructed further nonaffine entire solutions asymptotic to other minimizing cylindrical cones \cite[Theorem~6]{Simon}.

We prove the following theorem.
\begin{theorem}\label{main}
Let $M=\{(x,u(x)):x\in\bR^{2m}\}$ be a smooth entire minimal graph. Suppose that $R_i^{-1}M\to\mathbf C$ locally as varifolds with multiplicity one for some sequence $R_i\to\infty$. After a translation and, if necessary, a reflection in $z=0$, the graph is given by $u(x)=R\,u_{\text{\rm BDG}}(\frac{x}{R})$ for some $R>0$.
\end{theorem}
Rigidity problems for complete minimal hypersurfaces have been studied extensively in the literature: Simon and Solomon classified minimal hypersurfaces asymptotic to minimizing quadratic cones \cite[Theorem~0.3]{SimonSolomon}. For cylindrical cones, Simon and Edelen--Sz\'ekelyhidi obtained rigidity theorems for minimal hypersurfaces lying on one side of the cone \cite{SimonLiouville,EdelenSzekelyhidi}.

Simon developed both linear and nonlinear analysis near certain cylindrical cones \cite{SimonCylindrical}. The program had been extended further by works of Sz\'ekhylihidi \cite{Szekelyhidi, SzekelyhidiJDG, SzekelyhidiSurvey}. Recently, Mazzeo--Parker \cite{MazzeoParker} and Halavati--Spolaor \cite{HalavatiSpolaor} constructed interesting examples of singular minimal hypersurfaces that modeled on cylindrical cones.

Our interest is motivated by the corresponding parabolic problem of studying of ancient solutions to geometric flows that are asymptotic to a cylinder. For results on
ancient cylindrical mean curvature flows, see \cite{ADSAsymptotics, ADSUniqueness,BLClassification, BLPDEODI,BC,BCHigher, CHH,CHHW}. 

We now give a sketch of the proof. The main strategy is to identify a translation and rescaling that align $M=\{(x,z)\in \bR^{2m+1},z=u(x)\}$ with the model Bombieri--De Giorgi--Giusti solution. Comparisons of suitably normalized solutions also enter the uniqueness proofs of Angenent, Daskalopoulos, and \v Se\v sum for ancient mean curvature
flow \cite{ADSUniqueness}, and of Brendle, Daskalopoulos, and
\v Se\v sum for ancient Ricci flow \cite{BDS}.

 By Simon's theorem, $\mathbf C$ is the unique tangent cone of $M$ at infinity \cite[Theorem~2]{Simon}. Allard's regularity theorem \cite{Allard} implies that, away from the spine of $\mathbf{C}$ (in a scale-invariant sense), we can write $M$ as a normal graph of $w$ over $\mathbf C$. 

 Next, we analyze the zero level set $\{x\in\bR^{2m}:u(x)=0\}$ as a hypersurface in $\bR^{2m}$ asymptotic to $\mathbf C_0$. The level set itself need not be minimal, but its mean curvature decays at a power rate (Proposition~\ref{s-simon}\eqref{slice-curvature}). This allows us to identify the horizontal translation by adapting the analysis of Simon and Solomon \cite{SimonSolomon}.

    After the horizontal translation, the normal graph function $w$ satisfies an almost sharp estimate away from the spine. A sliding barrier argument uses this estimate to control $M$ near the spine and enlarge the region where it is a normal graph over $\mathbf C$. This argument plays a role analogous to that of non-concentration estimates for minimal hypersurfaces near cylindrical cones \cite{SimonCylindrical,SimonCAG,EdelenSzekelyhidi}. Related estimates also appear in the parabolic setting \cite{ADSAsymptotics,BC,CHH,SunWangXue}. Roughly speaking, the estimate controls the hypersurface near the spine by its behavior in the region where it is a normal graph. The barrier argument is inspired by Brendle's asymptotic analysis of ancient solutions
    to the Ricci flow \cite{BrendleRicci}.
    
     Next, we improve the almost sharp estimate to a sharp estimate. To this end, we write the minimal surface equation in the enlarged domain as $ \cL_{\mathbf C}w+E(w)=0$, where $\cL_{\mathbf{C}}$ is the linearized operator, and $E$ is the quadratic nonlinear error. Cutting off $w$ near the spine and extending by zero gives a forced Jacobi equation om the regular part of $\mathbf{C}$. The almost sharp estimate for $w$ and the size of the graphical region control the nonlinear error and the terms from differentiating the cutoff function. We then use linear analysis to derive a sharp estimate for $w$ away from the spine. Applying the barrier argument again enlarges the region where $M$ is a normal graph. We repeat the linear analysis to obtain that $w$ is approximated by a Jacobi field of the form $a_1z\,r^{\gamma_0}$. The coefficients $a_1$ corresponds to the rescaling that we need to perform to match the model solution. In the study of ancient mean curvature flow, Brendle and Choi also use barriers to enlarge the region where the flow is graphical over the cylinder, and then iterate the linear analysis \cite{BC}. In their analysis of the leading modes, they use the ODE lemma of Merle and Zaag \cite{MerleZaag}. In our case, we need to prove certain estimates for the fundamental solution of the linearized equation, and derive certain Liouville type theorem, following the work of Simon \cite{SimonCAG}.
    
    After matching the dilations, suitable vertical translations and rescalings of $M$ and the BDG graph give the same limits (Proposition~\ref{prop:level-scale}). This allows us to write $M$ as a normal graph over the BDG graph outside a compact set. We then use the comparison with the BDG graph to determine the vertical translation that cancels the leading displacement on the zero level set. The improved decay then gives $\sup_{|x|=R}|u(x)-u_{\on{BDG}}(x)|\to0$ as $R\to\infty$. The rigidity then follows from the maximum principle. A related comparison appears in the work of Bamler and Lai, who study the asymptotics of the difference of two mean curvature flows with matching leading mode \cite{BLPDEODI,BLClassification}.

    In Section \ref{sec:prelim}, we introduce the notation, and recall the estimates of Leon Simon in \cite{Simon}. In Section \ref{sec:fundamental-solution}, we study the fundamental solution of a linear equation in two variables. This includes a Liouville type theorem (Lemma \ref{lem:weighted-liouville}) and a construction of particular solutions (Proposition \ref{prop:particular-solution}). In Section \ref{sec:centering}, we describe the Simon--Solomon type estimate and use it to detect the horizontal translation. In Section \ref{sec:barrier}, we construct the barrier surface and describe the corresponding sliding barrier argument. In Section \ref{sec:sharp-asymptotic}, we prove the sharp estimate of the decay rate to the cone. In Section \ref{sec:bdg}, we complete the proof of Theorem \ref{main}.

    After completing this manuscript, the author learned from Professor G\'abor Sz\'ekelyhidi that Du, Su, Wang, Yang and Zhao had proved a rigidity theorem for minimal graphs asymptotic to $\mathbf{C}_{p,q}\times\bR$, where $\mathbf{C}_{p,q}$ is a minimizing Lawson cone.  
\subsection*{AI Disclosure}
    The author worked on this problem for a long time and had developed most of the proof, roughly through Proposition~\ref{prop:sharp-asymptotics}, by early 2026. The author developed the proof strategy
    and wrote all the proof. During the final audit, the author used AI tools to correct typos and polish the exposition.

\section{Preliminaries}\label{sec:prelim}
\subsection{The Simons Cone} 
Given $x\in \bR^{2m}$ and $(x,z)\in \bR^{2m+1}$, we denote $r=|x|$ and $\rho=\sqrt{|x|^2+z^2}$. We write the link of $\mathbf{C}_0$ as $ \Sigma=\mathbf C_0\cap S^{2m-1}=S^{m-1}({1}/{\sqrt2})\times S^{m-1}({1}/{\sqrt2})$. Let $U_+$ and $U_-$ be the components of $\bR^{2m}\setminus \mathbf{C}_0$ where $\sum_{i=1}^m x_i^2-\sum_{i=m+1}^{2m}x_i^2$ is positive and negative, respectively. We assume the unit normal of $\mathbf{C}_0\setminus \{0\}$, $\nu_{\mathbf C_0}(x) =r^{-1}(x_1,\ldots,x_m,-x_{m+1},\ldots,-x_{2m})$ points into $U_+$. We write its restriction to $\Sigma$ by $\nu_{\Sigma}$ and denote $\nu_{\mathbf{C}}(x,z)=(\nu_{\mathbf{C}_0}(x),0)$.

Let $U$ be an open set in $\bR^{2m}$ (resp. $\bR^{2m+1}$) and $M$ is a hypersurface in $\bR^{2m}$ (resp. $\bR^{2m+1}$). We say $M$ is a normal graph over $\mathbf{C}_0$ (resp. $\mathbf{C}$) in $U$, if there exists a smooth function $w(x)$ (resp. $w(x,z)$) defined on an open set of $\operatorname{reg}(\mathbf{C}_0)$ (resp. $\operatorname{reg}(\mathbf{C})$) such that $M\cap U=\{x+w(x)\,\nu_{\mathbf{C}_0}\}$ (resp. $\{(x,z)+w(x,z)\,\nu_{\mathbf{C}}\}$. Given $\mu>0$ and $R>0$, we define
  $$\Omega_{\mu,R}=\{(x,z)\in \bR^{2m+1}:r>R,\,|z|<\mu\,r\}.$$ 
\subsection{The Jacobi Operators on $\mathbf{C}_0$ and $\mathbf{C}$}
We define the Jacobi operator on $\mathbf{C}_0$ by
\[
 \cL_{\mathbf{C}_0}=\frac{\partial^2}{\partial r^2}+\frac{2m-2}{r}\frac{\partial}{\partial r}+\frac{\Delta_\Sigma+2m-2}{r^2}.
\]
Choose an orthonormal basis $(\varphi_i)_{i\geq 0}$ of $L^2(\Sigma)$ such that $-(\Delta_\Sigma+2m-2)\varphi_i=\lambda_i\,\varphi_i$, and $\lambda_0<\lambda_1\leq \lambda_2\leq \cdots$. Moreover, for each $i\geq 0$, we denote
\(
 \gamma_i^\pm=-\frac{2m-3}{2}
       \pm\sqrt{\frac{(2m-3)^2}{4}+\lambda_i}.
\) and $\beta_i=\gamma_i^+-\gamma_i^-=2\gamma_i^++2m-3$. In particular, $\gamma_0=\gamma_0^+$ satisfies $-2\leq \gamma_0<-1$ and $\beta_0\geq 1$.  We now list the first few eigenvalues $\lambda_i$.
\begin{enumerate}[\rm (i)]
\item We have $\lambda_0=2-2m$. In particular, $\lambda_0>-\frac{(2m-3)^2}{4}$ and hence $\mathbf{C}_0$ is strictly stable: i.e. for every $\psi\in C_c^\infty(\mathbf C_0\setminus \{0\})$, we have
\[
 \int_{\mathbf C_0}(|\nabla^{\mathbf C_0}\psi|^2-|h_{\mathbf C_0}|^2\psi^2)
 \geq\frac{4m^2-20m+17}{4}\int_{\mathbf C_0}r^{-2}\psi^2.
\]
Moreover, the cone $\mathbf{C}_0$ is minimizing by \cite{BDG} and strictly minimizing by \cite{HS}.
\item For each $1\leq i\leq 2m$, we have $\lambda_i=0$. The corresponding Jacobi fields $\la \bar{x},\nu_{\mathbf{C}_0}\rg$ are induced by translations in $\bR^{2m}$ by $\bar{x}$.
\item For each $2m+1\leq i \leq m^2+2m$, we have $\lambda_i=2m-2$. The corresponding Jacobi fields $\la Ax,\nu_{\mathbf{C}_0}\rg,\,A\in\fs\fo(2m)$ on $\mathbf{C}_0$ are induced by ambient rotations.
\item For each $i\geq m^2+2m+1$, we have $\lambda_i\geq 2m+2$.
\end{enumerate}
Moreover, we write the Jacobi operator on $\mathbf{C}$ by
$$\cL_{\mathbf{C}}=\frac{\partial^2}{\partial z^2}+\frac{\partial^2}{\partial r^2}+\frac{2m-2}{r}\frac{\partial}{\partial r}+\frac{\Delta_\Sigma+2m-2}{r^2}.$$ 
\subsection{The Hardt--Simon foliation}
In \cite[pp.~112--114]{HS}, Hardt and Simon showed that each $U_\pm$ contains a smooth complete minimizing leaf $S_\pm$, such that there exists some $R_{\operatorname{HS}}>0$ and in $\{r>R_{\operatorname{HS}}\}$, $S_{\pm}$ is a normal graph of some smooth function $\Psi_\pm$ over $\mathbf{C}_0$. After a normalization, $\Psi_{\pm}$ satisfies \( \Psi_\pm(r)=\pm r^{\gamma_0}+o(r^{\gamma_0})\) as $r\to\infty$. Such $S_{\pm}$ is unique, and its positive dilations foliate $U_\pm$. For $\lambda\in \bR$, we define $S(\lambda)\subset \bR^{2m}$ by
\[
 S(\lambda)=
 \begin{cases}
 \lambda^{\frac{1}{1-\gamma_0}}S_+,&\lambda>0,\\
 \mathbf C_0,&\lambda=0,\\
 |\lambda|^{\frac{1}{1-\gamma_0}}S_-,&\lambda<0,
 \end{cases}
\]
with normal pointing toward increasing $\lambda$. Moreover, for $\lambda\neq 0$, we define $\Psi_{\lambda}(r)=|\lambda|^{\frac{1}{1-\gamma_0}}\,\Psi_{\pm}(|\lambda|^{-\frac{1}{1-\gamma_0}}\,r)$ so that $S(\lambda)$ is the normal graph of $\Psi_{\lambda}$ over $\mathbf{C}_0$ in $\{r>R_{\operatorname{HS}}\,|\lambda|^{\frac{1}{1-\gamma_0}}\}$. On $S_{\pm}$, the ratio $\frac{\on{dist}(x,\mathbf{C}_0)}{|x|^{\gamma_0}}$ is positive and tends to 1 as $x\to\infty$. By dilation, there exists some constant $C>0$ such that $C^{-1}|\lambda||x|^{\gamma_0}\leq \on{dist}(x,\mathbf{C}_0)\leq C\,|\lambda||x|^{\gamma_0}$ for $x\in S(\lambda)$ with $x\neq 0$. We now describe some quantitative estimate on the Hardt--Simon surface. Let us put $S=S_+$, with $\nu_S$ pointing away from $\mathbf C_0$.

The following Lemma is essentially due to Hardt--Simon, we refer to the version by Sz\'ekelyhidi \cite[Lemma 3.16]{SzekelyhidiJDG} and its proof.
\begin{lemma}\label{HS-radial-powers}
    Fix $a\in [\gamma_0-\frac{1}{4},\gamma_0)$. There exists a smooth function $F_a$ on $\bR^{2m}\setminus \{0\}$, homogeneous of degree $a$, with $r^{a}\leq F_a\leq C\,r^{a}$. Moreover, for every $\lambda\in \bR$, we have $(\lp_{S(\lambda)}+|h_{S(\lambda)}|^2)F_a\leq -\frac{\gamma_0-a}{2}\,r^{a-2}$ on $S(\lambda)\cap \{r>0\}$.
\end{lemma}
Given a hypersurface $M\subset \bR^{2m+1}$ and an open set $U\subset\bR^{2m+1}$, we define
\[
 D(M,U)=\inf\big\{\lambda>0:M\cap U\subset
          \bigcup_{\tau\in[-\lambda,\lambda]}(S(\tau)\times\bR)\big\},
\]
The identity $R^{-1}S(\lambda)=S(R^{\gamma_0-1}\lambda)$ implies
\(
 D(R^{-1}M,U)=R^{\gamma_0-1}D(M,RU).
\)

\subsection{Minimal Graphs}
Let $u:\bR^{2m}\to\bR$ be a smooth entire solution of the minimal
surface equation. Write $M=\{(x,u(x)):x\in\bR^{2m}\}$ and
$M^{(z)}=\{x\in\bR^{2m}:u(x)=z\}$.
We choose the downward unit normal
\(
 \nu_M=(1+|\nabla^{\bR^{2m}}u|^2)^{-\frac{1}{2}}(\nabla^{\bR^{2m}}u,-1).
\)
The graph of $u$ is an area-minimizing boundary. The following result is due to Simon.
\begin{proposition}[Simon {\cite{Simon}}]\label{s-simon}
Assume that $R_i^{-1}M\to\mathbf C$ locally as varifolds with multiplicity one for some $R_i\to\infty$. Then $\mathbf{C}$ is the unique tangent cone of $M$ at infinity. Moreover, after replacing $u$ by $-u$ if necessary, the following hold.
\begin{enumerate}[\rm (i)]
\item\label{s-rough} For each $\mu>0$, there is $R_0>0$ such that
$M$ is a normal graph of $w$ over $\mathbf C$ in $\Omega_{\mu,R_0}$.
The domain of $w$ contains $\mathbf C\cap\Omega_{\mu,R_0}$, and
$\frac{\partial w}{\partial z}>0$. For every integer $k\geq0$, we have \(\lim_{R\to\infty}\sup_{\mathbf C\cap\Omega_{\mu,R}}
 \sum_{j=0}^k r^{j-1}|(D^{\mathbf C})^jw|=0.\)
\item\label{s-simon-sign} As $R\to\infty$, $\frac{u(Rx)}{R}\to\pm\infty$ locally uniformly on $U_\pm$.
\item\label{translated-limits} Let $(x_i,z_i)\in M$ with $r_i=|x_i|\to\infty$. Then a subsequence of $r_i^{-1}(M-z_i\frac{\partial}{\partial z})$ converges to $S(\lambda)\times\bR$ for some $\lambda\in\bR$, smoothly with multiplicity one on compact subsets of $\{r>0\}$.
\item\label{s-simon-growth} For every $\ve>0$, we have $|\nabla^{\bR^{2m}}u(x)|\leq C|x|^{-\gamma_0+\ve}$ for all sufficiently large $|x|$.
\item\label{s-vertical-decay}
For every $\ve,\mu>0$ and integer $k\geq0$, there exist $C,R_0>0$ such that
\[
 \sum_{j=0}^k r^j
 \Big|(D^{\mathbf C})^j\frac{\partial w}{\partial z}\Big|
 \leq Cr^{\gamma_0+\ve}
\]
on $\mathbf C\cap\Omega_{\mu,R_0}$.
\item\label{slice-curvature}
For every $\ve>0$ and integer $k\geq0$, there exist $C,R_0>0$ such that
\[
 \sum_{j=0}^k r^j|(D^{M^{(0)}})^j H_{M^{(0)}}|
 \leq Cr^{\gamma_0-1+\ve}
\]
on $M^{(0)}\cap\{r>R_0\}$.
\end{enumerate}
\end{proposition}
\begin{proof}
The uniqueness of the tangent cone follows from \cite[Theorem~2]{Simon}. The normal graph representation in (\ref{s-rough}) and the positivity of $\frac{\p w}{\p z}$ follow from \cite[proof of Theorem~2, pp.~667--668,
(4) and (7)]{Simon}. Interior elliptic estimates imply the convergence of all higher derivatives. Assertion \eqref{s-simon-sign} follows from \cite[Theorem~4(i), p.~673]{Simon}.

For \eqref{translated-limits}, we set $u_i(x)=r_i^{-1}(u(r_i x)-z_i)$ for each $i$. After passing to a subsequence, we assume $x_i/r_i\to\omega\in S^{2m-1}$. Since $u_i(x_i/r_i)=0$ and $|\nabla^{\bR^{2m}} u_i(x_i/r_i)|=|\nabla^{\bR^{2m}} u(x_i)|\to\infty$, the rescaled graphs have a multiplicity-one subsequential limit of the form $S(\lambda)\times\bR$ by \cite[Lemma~(4.2) and proof of Theorem~4(iv)]{Simon}. \eqref{s-simon-growth} follows from \cite[Theorem~5, pp.~679--680]{Simon} and the fact that $\mathbf C_0$ is strictly minimizing and strictly stable,
 
To prove \eqref{s-vertical-decay}, we differentiate the minimal surface
equation along $\frac{\p}{\p z}$. By \eqref{s-rough}, this gives a linear equation satisfying the assumption of \cite[(2.12) and Remark~(2.13)]{Simon} on $\mathbf C\cap\{r>R_0+\frac{|z|}{L}\}$, provide $L$ and $R_0$ are sufficiently large. Applying \cite[Lemma~1 and Remark~(2.14)]{Simon} on $\mathbf C\cap\{r>R_0+\frac{|z|}{L}\}$ gives \( \frac{\partial w}{\partial z}(r\omega,0)\leq Cr^{\gamma_0+\ve}\) for $r$ sufficiently large. Using \eqref{s-rough} again and applying the Harnack inequality along $\{(r\omega,t):|t|\leq(2\mu+2)r\}$, we conclude that $\frac{\partial w}{\partial z}(r\omega,z)\leq Cr^{\gamma_0+\ve}$ provided $|z|\leq (2\mu+2)r$. The conclusion of \eqref{s-vertical-decay} holds on $\{|z|<\mu r\}$ by standard interior estimate.

For \eqref{slice-curvature}, we fix $\omega\in\Sigma$ and set $y=r\omega+w(r\omega,0)\,\nu_{\Sigma}(\omega)$ for some sufficiently large $r$. Moreover, we may assume that $r\leq |y|\leq 2r$. We compare the mean curvature of two hypersurfaces $M$ and $M^{(0)}\times \bR$, where the normal graph function is represented by $w(x,z)$ and $w(x,0)$. Note that the derivative of both functions along the $\mathbf{C}_0$ direction agree at $(r\omega,0)$, and we must have
\begin{align*}
\sum_{j=0}^k r^{j+1}\big|(D^{M^{(0)}})^jH_{M^{(0)}}(y)\big|
&\le C\sum_{j=0}^{k+2}r^{j-1}
 \big|(D^{\mathbf C})^j(w-w(\cdot,0))(r\omega,0)\big|\\
&\le C\sum_{j=0}^{k+1}r^j\,
 \Big|(D^{\mathbf C})^j\frac{\partial w}{\partial z}(r\omega,0)\Big|\\
&\le Cr^{\gamma_0+\varepsilon},
\end{align*}
where the last inequality follows from \eqref{s-vertical-decay}. This completes the proof.
\end{proof}
In the rest of this manuscript, we assume that Proposition \ref{s-simon} holds for $u(x)$ instead of $-u(x)$.
\section{The Fundamental Solution}\label{sec:fundamental-solution}
In this section, we study a linear PDE defined on $\bR^2$ or $\{(r,z)\in \bR^2:r\geq 0\}$. We write $\rho=\sqrt{r^2+z^2}$. Given a function $h(r,z)$, we have
\[
r^{-\gamma_0}\cL_{\mathbf{C}}(r^{\gamma_0}\,h)=\frac{\p^2h}{\p r^2}+\frac{\beta_0+1}{r}\frac{\p h}{\p r}+\frac{\p^2h}{\p z^2}.
\]
We will construct a fundamental solution for this operator. For $s>0$, $t\in\bR$, and $r\geq0$ with $(r,z)\neq(s,t)$, we define a function
\[
 \Phi_{(s,t)}(r,z)=-\frac{1}{2\pi}\int_0^\pi
 \frac{\sin^{\beta_0}\theta\,d\theta}
 {(r^2+s^2-2rs\cos\theta+(z-t)^2)^{\frac{\beta_0+1}{2}}}.
\]

\begin{lemma}\label{lem:green-fundamental}
For $r,s>0$, $z\in\bR$, we have
\[
\int_{-\infty}^{\infty}|\Phi_{(s,t)}(r,z)|\,dt
 \leq C\max\{r,s\}^{-\beta_0},
\]
where $C$ depends only on $\beta_0$. Moreover, for $s>0$, $t\in \bR$ and $\zeta\in C_c^\infty((0,\infty)\times\bR)$, we have
\[
 \int_0^\infty\int_{-\infty}^{\infty}\Phi_{(s,t)}(r,z)\Big(\frac{\p}{\p r}\Big(r^{\beta_0+1}\frac{\p \zeta}{\p r}\Big)+r^{\beta_0+1}\frac{\p^2\zeta}{\p z^2}\Big)\,dz\,dr=\zeta(s,t).
\]
\end{lemma}
\begin{proof}
By symmetry, we assume that $r\geq s$. Since $r^2+s^2-2rs\cos\theta\geq r^2\sin^2\theta$, the substitution $t=z+r\,\sin(\theta)\xi$ gives
\begin{align*}
 \int_{-\infty}^{\infty}|\Phi_{(s,t)}(r,z)|\,dt
 &\leq \frac{1}{2\pi}\int_0^\pi\int_{-\infty}^{\infty}
 \frac{\sin^{\beta_0}\theta\,dt\,d\theta}
 {(r^2\sin^2\theta+(z-t)^2)^{\frac{\beta_0+1}{2}}}\\
 &=\frac{r^{-\beta_0}}{2}\int_{-\infty}^{\infty}
 \frac{d\xi}{(1+\xi^2)^{\frac{\beta_0+1}{2}}}
 \leq Cr^{-\beta_0}.
\end{align*}
In particular, this implies $\Phi_{(s,t)}$ is locally integrable in $(r,z)$.
Fix $s>0$, $t\in\bR$, and $\zeta\in C_c^\infty((0,\infty)\times\bR)$.
For $0<\theta<\pi$, differentiation gives
\begin{align*}
 &\sin^{\beta_0}\theta
 \Big(\frac{\partial^2}{\partial r^2}
 +\frac{\beta_0+1}{r}\frac{\partial}{\partial r}
 +\frac{\partial^2}{\partial z^2}\Big)
 (r^2+s^2-2rs\cos\theta+(z-t)^2)^{-\frac{\beta_0+1}{2}}\\
 &=\frac{(\beta_0+1)s}{r}\frac{\partial}{\partial\theta}
 \Big(\frac{\sin^{\beta_0+1}\theta}
 {(r^2+s^2-2rs\cos\theta+(z-t)^2)^{\frac{\beta_0+3}{2}}}\Big).
\end{align*}
Multiply the identity by $-\frac{1}{2\pi}r^{\beta_0+1}\zeta$ and integrate over $\theta\in (\ve,\pi)$. Applying the divergence theorem and sending $\ve\to 0$ gives
\begin{align*}
 &\int_0^\infty\int_{-\infty}^{\infty}\Phi_{(s,t)}(r,z)
 \Big(\frac{\partial}{\partial r}
     \Big(r^{\beta_0+1}\frac{\partial\zeta}{\partial r}\Big)
     +r^{\beta_0+1}\frac{\partial^2\zeta}{\partial z^2}\Big)\,dz\,dr\\
 &=\lim_{\varepsilon\downarrow0}\frac{\beta_0+1}{2\pi}
 \int_0^\infty\int_{-\infty}^{\infty}
 \frac{(s\sin\varepsilon)^{\beta_0+1}
       (\frac{r}{s})^{\beta_0}\zeta(r,z)}
 {((r-s\cos\varepsilon)^2+(z-t)^2+s^2\sin^2\varepsilon)^{
       \frac{\beta_0+3}{2}}}\,dz\,dr \\
 &=\lim_{\varepsilon\downarrow0}\frac{\beta_0+1}{2\pi}
 \int_0^{2\pi}\int_0^\infty
 \frac{R\,|\cos\varepsilon+R\sin\varepsilon\cos\theta|^{\beta_0}}
 {(1+R^2)^{\frac{\beta_0+3}{2}}}\\[-2pt]
 &\hspace{5em}{}\cdot
 \zeta\big(s(\cos\varepsilon+R\sin\varepsilon\cos\theta),
           t+sR\sin\varepsilon\sin\theta\big)\,dR\,d\theta\\
 &=(\beta_0+1)\zeta(s,t)\int_0^\infty
 \frac{R\,dR}{(1+R^2)^{\frac{\beta_0+3}{2}}}\\
 &=\zeta(s,t)\big[-(1+R^2)^{-\frac{\beta_0+1}{2}}\big]_0^\infty
 =\zeta(s,t).
\end{align*}
Here, in the second identity we are writing $(r,z)=(s(\cos(\ve)+R\sin(\ve) \cos(\theta)),t+s\,R\,\sin(\ve) \sin(\theta))$ so that $dr\,dz=s^2\sin(\ve)^2\,R\,dR\,d\theta$. This completes the proof. 
\end{proof}

\begin{lemma}\label{weighted-kernel}
Let $f(r,z)$ be smooth on $(0,\infty)\times\bR$ such that $f=0$ on $\{0<r<r_0\}$ for some $r_0>0$. We define $h(r,z)$ as follows:
\begin{enumerate}[\rm (i)]
\item\label{weighted-potential} If
\(
 \int_0^\infty\int_{-\infty}^{\infty}
 \frac{|f(s,t)|s^{\beta_0+1}}{(s^2+t^2)^{\frac{\beta_0+2}{2}}}\,dt\,ds<\infty,
\)
then we set
\[
 h(r,z)=\int_0^\infty\int_{-\infty}^{\infty}
       \big(\Phi_{(s,t)}(0,0)-\Phi_{(s,t)}(r,z)\big)
       f(s,t)s^{\beta_0+1}\,dt\,ds.
\]
\item\label{weighted-potential-direct} If
\(
 \int_0^\infty\int_{-\infty}^{\infty}
 \frac{|f(s,t)|s^{\beta_0+1}}{(s^2+t^2)^{\frac{\beta_0+1}{2}}}\,dt\,ds<\infty,
\)
then we set
\[
 h(r,z)=-\int_0^\infty\int_{-\infty}^{\infty}
       \Phi_{(s,t)}(r,z)f(s,t)s^{\beta_0+1}\,dt\,ds.
\]
\end{enumerate}
In either case, the integral defining $h(r,z)$ converges absolutely and defines a function with a smooth even extension in $r$. Moreover, we have
\[
 \frac{\partial^2 h}{\partial r^2}
 +\frac{\beta_0+1}{r}\frac{\partial h}{\partial r}
 +\frac{\partial^2 h}{\partial z^2}=-f
\]
on $\{r>0\}$.
\end{lemma}
\begin{proof}
The definition of $\Phi_{(s,t)}$ and the mean value theorem give $|\Phi_{(s,t)}(r,z)|
 \leq \frac{C}{(s^2+t^2)^{\frac{\beta_0+1}{2}}}$, and $|\Phi_{(s,t)}(0,0)-\Phi_{(s,t)}(r,z)|
 \leq \frac{C}{(s^2+t^2)^{\frac{\beta_0+2}{2}}}$, provided $s^2+t^2$ is sufficiently large.
For \(R>r_0\) and \(r_0\leq s\leq R\), the smoothness of \(f\) and Lemma \ref{lem:green-fundamental} gives
\[
s^{\beta_0+1}\int_{-R}^{R}
|\Phi_{(s,t)}(r,z)f(s,t)|\,dt
\leq C_R\frac{s^{\beta_0+1}}{\max\{r,s\}^{\beta_0}}
\leq C_Rs.
\]
Since \(f=0\) for \(s<r_0\) and \(\Phi_{(s,t)}(0,0)\) is bounded for \(s\geq r_0\), we conclude that the integral defining $h(r,z)$ converges absolutely to an even function for all $(r,z)\in \bR^2$. Moreover,
\begin{align*}
 &\int_{[r_0,R]\cap(r-\varepsilon,r+\varepsilon)}\int_{-R}^R
 |\Phi_{(s,t)}(r,z)f(s,t)|s^{\beta_0+1}\,dt\,ds\\
& \leq C_R\int_{[r_0,R]\cap(r-\varepsilon,r+\varepsilon)}s\,ds
 \leq 2RC_R\varepsilon .
\end{align*}
For fixed $R$ and $\varepsilon>0$, the function $$(r,z)\to
 \int_{[r_0,R]\setminus(r-\varepsilon,r+\varepsilon)}\int_{-R}^R
 \Phi_{(s,t)}(r,z)f(s,t)s^{\beta_0+1}\,dt\,ds$$ is continuous by the dominated convergence theorem. Letting $\varepsilon\downarrow0$ then implies the continuity of $h$ on $(0,\infty)\times \bR$.

Let $\zeta\in C_c^\infty((0,\infty)\times\bR)$.
Applying Fubini's theorem and
Lemma~\ref{lem:green-fundamental} yields, in either case,
\begin{align*}
&\int_0^\infty\int_{-\infty}^{\infty}h(r,z)
\Big[
\frac{\partial}{\partial r}
\Big(r^{\beta_0+1}\frac{\partial\zeta}{\partial r}\Big)
+r^{\beta_0+1}\frac{\partial^2\zeta}{\partial z^2}
\Big]\,dz\,dr\\
&=-\int_0^\infty\int_{-\infty}^{\infty}
f(s,t)\zeta(s,t)s^{\beta_0+1}\,dt\,ds.
\end{align*}
Consequently, $h$ solves the equation 
\(
\frac{\partial^2h}{\partial r^2}
+\frac{\beta_0+1}{r}\frac{\partial h}{\partial r}
+\frac{\partial^2h}{\partial z^2}=-f
\)
weakly on $\{r>0\}$. Interior elliptic regularity implies that
$h\in C^\infty((0,\infty)\times\bR)$, and satisfies \(
\frac{\partial^2h}{\partial r^2}
+\frac{\beta_0+1}{r}\frac{\partial h}{\partial r}
+\frac{\partial^2h}{\partial z^2}=-f
\). This completes the proof.
\end{proof}
Next, we describe a Liouville type result.
\begin{lemma}\label{lem:weighted-liouville}
Let $h$ be smooth and even on $\bR^2$, and suppose that it satisfies
\[
 \frac{\partial^2h}{\partial r^2}
 +\frac{\beta_0+1}{r}\frac{\partial h}{\partial r}
 +\frac{\partial^2h}{\partial z^2}=0
\]
for $r>0$. If $|h|\leq C(1+\rho)^{1+\ve}$ for some $\ve<1$, then $h(r,z)=h(z)$ is an affine function in $z$. If $h=o(\rho)$ as $\rho\to\infty$, then $h$ is constant.
\end{lemma}
\begin{proof}
We may assume $0<\ve<1$. For every $j\geq 0$, the function $\frac{\p^jh}{\p z^j}$ satisfies the same equation as $h$. For any $R\geq 1$, we choose a smooth cut-off function $\zeta:[0,\infty)\to [0,1]$ with $\zeta=1$ on $[0,1]$ and $\zeta=0$ on $[2,\infty)$. Multiplying the equation for $\frac{\p^jh}{\p z^j}$ by $r^{\beta_0+1}\,\zeta(\frac{\rho}{R})^2\,\frac{\p^jh}{\p z^j}$ and applying the divergence theorem gives
\begin{align*}
    \int_{\{r>0\}\cap \{\rho<R\}}r^{\beta_0+1}\Big|\frac{\p^{j+1}h}{\p z^{j+1}}\Big|^2\,dr\,dz
    &\leq \int_{\{r>0\}}r^{\beta_0+1}\Big|\gd \big(\zeta(\frac{\rho}{R})\frac{\p^j h}{\p z^j}\big)\Big|^2\,dr\,dz\\
    &=\int_{\{r>0\}}r^{\beta_0+1}\,\big|\gd \zeta(\frac{\rho}{R})\big|^2\,\Big|\frac{\p^jh}{\p z^j}\Big|^2dr\,dz\\
    &\leq \frac{C}{R^2}\int_{\{r>0\}\cap \{\rho<2R\}}r^{\beta_0+1}\Big|\frac{\p^jh}{\p z^j}\Big|^2\,dr\,dz.
\end{align*}
Fix any integer $k\geq 1$, iterating this estimate with $j=k-1,\cdots,0$ at radii $R,2R,\cdots,2^{k-1}R$ gives
\begin{align*}
\int_{\{r>0\}\cap \{\rho<R\}}r^{\beta_0+1}\Big|\frac{\p^{k}h}{\p z^{k}}\Big|^2\,dr\,dz&\leq C_k\,R^{-2k}\int_{\{r>0\}\cap \{\rho<2^kR\} }r^{\beta_0+1}\,h^2\,dr\,dz\\
&\leq C_k\,R^{\beta_0+5+2\ve-2k}.
\end{align*}
Since $C_k$ is independent of $R$, we conclude that if $k>\frac{\beta_0+5+2\ve}{2}$, then $\frac{\p ^k h}{\p z^k}=0$. In particular, for each $r>0$, $h(r,z)$ is a polynomial in $z$. Since $1+\ve<2$, the growth of $h$ implies the polynomial has degree at most one, and hence $\frac{\p^2h}{\p z^2}=0$. This implies $\frac{\p}{\p r}(r^{\beta_0+1}\frac{\p h}{\p r})=0$. Hence, for each $z\in \bR$, $r^{\beta_0+1}\frac{\p h}{\p r}$ is constant in $r$ and tends to zero as $r\to 0$. We then conclude that $h$ is independent of $r$, and hence $h$ is an affine function in $z$. If $h=o(\rho)$, then taking $r=0$ and sending $z\to\infty$ implies $h$ is constant. This completes the proof.  
\end{proof}
The next Proposition is crucial for our analysis to improve the asymptotics.
\begin{proposition}{\label{prop:particular-solution}}
Let $0\leq\ve<\min\{\frac18,-1-\gamma_0\}$. Suppose that $h$ is smooth
on $\bR^2$, even in $r$, and satisfies
\[
 \frac{\partial^2h}{\partial r^2}
 +\frac{\beta_0+1}{r}\frac{\partial h}{\partial r}
 +\frac{\partial^2h}{\partial z^2}=-f
\]
on $\{r>0\}$. Assume that $f=0$ for
$0<r<r_0(1+|z|)^{\frac{1+\ve}{1-\gamma_0}}$ for some $r_0>0$.
\begin{enumerate}[\rm (i)]
\item\label{particular-solution-affine}
If $|h|\leq C_0(1+\rho)^{1+\ve}$ and
$|f|\leq C_0(1+\rho)^{2+2\ve}r^{\gamma_0-3}$, then there exist $a_1\in\bR$ such that
\[
 |h(r,z)-h(0,0)-a_1z|\leq
 \frac{C(1+\rho)^{1+\ve}}{1+r(1+\rho)^{-\frac{1+\ve}{1-\gamma_0}}}.
\]
\item\label{particular-solution-constant}
If $\ve=0$, $|h|\leq C_0(1+\rho)^{\frac12}$ and $|f|\leq C_0(1+\rho)^{\frac32}r^{\gamma_0-3}$, then there exists $a_2\in\bR$ such that
\[
 |h(r,z)-a_2|\leq
 \frac{C(1+\rho)^{\frac12}}{1+r(1+\rho)^{-\frac{1}{1-\gamma_0}}}.
\]
\end{enumerate}
\end{proposition}
\begin{proof}
    We set $\alpha=1+\ve$ under assumption \eqref{particular-solution-affine} and $\alpha=\frac12$ under assumption \eqref{particular-solution-constant}. For all $T\geq1$, we define $A_T=\{(s,t):s>0,\ T\leq1+\sqrt{s^2+t^2}<2T\}$. On the support of $f(s,t)$, we have $s\geq r_0$ and $1+\sqrt{s^2+t^2}\leq s+1+|t|\leq C\,s^{\frac{1-\gamma_0}{1+\ve}}$. Consequently, on $A_T$ we have $|f(s,t)|\leq C\,T^{\alpha+1+\ve}s^{\gamma_0-3}$ and $f(s,t)=0$ for $s<C^{-1}T^{\frac{1+\ve}{1-\gamma_0}}$. Since $|t|\leq2T$ and $s^{\beta_0-1}\leq(2T)^{\beta_0-1}$ on $A_T$, we have
\[
\int_{A_T}|f(s,t)|s^{\beta_0+1}\,dt\,ds
 \leq CT^{\beta_0+\alpha+1+\ve}
 \int_{C^{-1}T^{\frac{1+\ve}{1-\gamma_0}}}^{\infty}s^{\gamma_0-1}\,ds
 \leq CT^{\beta_0+\alpha+\frac{1+\ve}{1-\gamma_0}}.
\]
Under the assumption of \eqref{particular-solution-affine},  we have $\alpha+\frac{1+\ve}{1-\gamma_0}\in(1,2)$, and the above estimate implies $|f(s,t)|s^{\beta_0+1}(s^2+t^2)^{-\frac{\beta_0+2}{2}}$ is integrable over $\{s>0\}$. Similarly, under the assumption of \eqref{particular-solution-constant}, we have $\alpha+\frac{1+\ve}{1-\gamma_0}<1$ and $|f(s,t)|s^{\beta_0+1}(s^2+t^2)^{-\frac{\beta_0+1}{2}}$ is integrable over $\{s>0\}$. We define $\bar{h}(r,z)$ such that
\[
 h(r,z)-\bar h(r,z)=\int_0^\infty\int_{-\infty}^{\infty}
 \big(\Phi_{(s,t)}(0,0)-\Phi_{(s,t)}(r,z)\big)
 f(s,t)s^{\beta_0+1}\,dt\,ds
\]
under the assumption of \eqref{particular-solution-affine} and
\[
 h(r,z)-\bar h(r,z)=-\int_0^\infty\int_{-\infty}^{\infty}
 \Phi_{(s,t)}(r,z)f(s,t)s^{\beta_0+1}\,dt\,ds
\]
under the assumption of \eqref{particular-solution-constant}. In either case, Lemma~\ref{weighted-kernel} implies that $\bar h$ is smooth and even in $r$ and satisfies
\[
 \frac{\partial^2\bar h}{\partial r^2}
 +\frac{\beta_0+1}{r}\frac{\partial\bar h}{\partial r}
 +\frac{\partial^2\bar h}{\partial z^2}=0
\]
for $r>0$. 

Fix $r>0$ and $z\in\bR$, and let $R=1+\rho$. By Lemma~\ref{lem:green-fundamental}, we have
\[
 \int_{-\infty}^{\infty}|\Phi_{(s,t)}(r,z)|\,dt
 \leq C\max\{r,s\}^{-\beta_0}
 \leq C\frac{s^{1-\beta_0}}{r+s}.
\]
It follows that
\begin{align*}
 \int_{A_T}|\Phi_{(s,t)}(r,z)f(s,t)|s^{\beta_0+1}\,dt\,ds
 &\leq C\,T^{\alpha+1+\ve}
 \int_{C^{-1}T^{\frac{1+\ve}{1-\gamma_0}}}^{\infty}
 \frac{s^{\gamma_0-1}}{r+s}\,ds\\
 &\leq \frac{C\,T^\alpha}{1+r\,T^{-\frac{1+\ve}{1-\gamma_0}}}.
\end{align*}
Summing over $T=2^k<2R$ gives
\[
 \int_{\{s>0,\,1+\sqrt{s^2+t^2}<2R\}}
 |\Phi_{(s,t)}(r,z)f(s,t)|s^{\beta_0+1}\,dt\,ds
 \leq \frac{CR^\alpha}{1+rR^{-\frac{1+\ve}{1-\gamma_0}}}.
\]
Under the assumption of \eqref{particular-solution-affine}, we also use $|\Phi_{(s,t)}(0,0)|\leq CT^{-\beta_0-1}$ on $A_T\cap\{f\neq0\}$. This gives
\begin{align*}
 &\int_{\{s>0,\,1+\sqrt{s^2+t^2}<2R\}}
 |\Phi_{(s,t)}(0,0)f(s,t)|s^{\beta_0+1}\,dt\,ds\\
 &\leq C\sum_{k=0}^{\lfloor\log_2(2R)\rfloor}
 (2^k)^{\alpha+\frac{1+\ve}{1-\gamma_0}-1}
 \leq CR^{\alpha+\frac{1+\ve}{1-\gamma_0}-1}.
\end{align*}
For $T\geq2R$ and $(s,t)\in A_T$, we have $\sqrt{s^2+t^2}>2\rho$ and $\sqrt{s^2+t^2}\geq\frac{T}{2}$. This implies $|\Phi_{(s,t)}(r,z)|\leq C\,T^{-\beta_0-1}$, and the
mean value theorem gives $|\Phi_{(s,t)}(0,0)-\Phi_{(s,t)}(r,z)|\leq C\,R\,T^{-\beta_0-2}.$ Thus, under the assumption of \eqref{particular-solution-affine}, we have
\begin{align*}
 &\int_{\{s>0,\,1+\sqrt{s^2+t^2}\geq2R\}}
 |\Phi_{(s,t)}(0,0)-\Phi_{(s,t)}(r,z)|\,|f(s,t)|s^{\beta_0+1}\,dt\,ds\\
 &\leq CR\sum_{k=1}^{\infty}(2^kR)^{\alpha+\frac{1+\ve}{1-\gamma_0}-2}
 \leq CR^{\alpha+\frac{1+\ve}{1-\gamma_0}-1}.
\end{align*}
Similarly, under assumption \eqref{particular-solution-constant}, we obtain
\begin{align*}
 &\int_{\{s>0,\,1+\sqrt{s^2+t^2}\geq2R\}}
 |\Phi_{(s,t)}(r,z)f(s,t)|s^{\beta_0+1}\,dt\,ds\\
 &\leq C\sum_{k=1}^{\infty}(2^kR)^{\alpha+\frac{1+\ve}{1-\gamma_0}-1}
 \leq CR^{\alpha+\frac{1+\ve}{1-\gamma_0}-1}.
\end{align*}
Since $r+R^{\frac{1+\ve}{1-\gamma_0}}\leq2R$, combining these inequalities gives
\[
 |h(r,z)-\bar h(r,z)|
 \leq \frac{CR^\alpha}{1+rR^{-\frac{1+\ve}{1-\gamma_0}}}
\]
for $r>0$. The estimate extends to $r=0$ by continuity. In particular, we have $|\bar h|\leq CR^\alpha$. Under the assumption of \eqref{particular-solution-affine}, Lemma~\ref{lem:weighted-liouville} implies $\bar h(r,z)=\bar h(z)$ is an affine function in $z$. Since $\bar{h}(0,0)=h(0,0)$, we have $\bar h(r,z)=h(0,0)+a_1\,z$ for some $a_1\in \bR$. Under the assumption of \eqref{particular-solution-constant}, we have $\bar h=a_2$ for some $a_2\in \bR$. This completes the proof.
\end{proof}
\section{Decay Estimate of Level Set}\label{sec:centering}
In this section, we assume that $V\subset\bR^{2m}$ is the normal graph of $\psi$ over $\mathbf C_0$ outside a compact set. Suppose that for some $R_0>0$ and $0<\ve<-1-\gamma_0$, and for every integer $k\geq0$, we have $\sup_{\omega\in\Sigma} r^{k-1}|(D^{\mathbf C_0})^k\psi(r\omega)|\to0$ as $r\to\infty$ and $r^k|(D^{V})^kH_{V}(x)|\leq C_k\,r^{\gamma_0-1+\ve}$ on $V\cap\{|x|>R_0\}$. 

The following estimate could be understood as a polynomial convergence result, it is standard when $V$ is a minimal hypersurface and is easy to generalize to the current setting. We include the proof for the convenience of the reader. 
\begin{lemma}\label{lem:radial-decay}
    For every $p\in (0,1)$, we have $|\la x,\nu_V\rg|\leq C\,r^{1-p}$ on $V$ provided $r$ is sufficiently large.
\end{lemma}
\begin{proof}
    It follows from the assumption that the map $x\mapsto x+R^{-1}\psi(Rx)\nu_{\mathbf C_0}(x)$ converges smoothly on every compact annulus of $\mathbf{C}_0$. In particular, we have $r^{-1}\la x,\nu_V(x)\rg\to0$ uniformly on $V$ as $r\to\infty$. 

    Suppose that $r^{p-1}|\la x,\nu_V(x)\rg|$ is unbounded as $r\to\infty$. For each integer $i\geq1$, we put
\[
 s_i=\min\big\{|x|:x\in V,\, |x|\geq R_0,\,|x|^{p-1}|\la x,\nu_V(x)\rg|\geq2^i\big\}.
\]
    Note that the minimum exists for all $i\geq 1$ provided $R_0$ is sufficiently large. Next, for each $i\geq 1$, we choose $x_i$ maximizing $r^{-1}|\la x,\nu_{V}\rg|$ on $V\cap\{r\geq s_i\}$ and set $R_i=|x_i|$. In particular, we have $R_i\geq s_i\geq2^{\frac{i}{p}}$ and
\[
 R_i^{p-1}|\la x_i,\nu_{V}(x_i)\rg|
 \geq \Big(\frac{R_i}{s_i}\Big)^p 2^i\geq2^i.
\]
We fix $x\in R_i^{-1}\,V$ such that $R_i\,|x|\geq R_0$, we then distinguish two cases:

\textit{Case 1.} Suppose that $R_i\,|x|<s_i$, then the definition of $s_i$ implies that
\[
\Big|\frac{\la R_i\,x,\nu_V(R_i\,x)\rg}{\la x_i,\nu_V(x_i)\rg}\Big|\leq \frac{2^i\,|x|^{1-p}}{R_i^{p-1}\,|\la x_i,\nu_V(x_i)\rg|}\leq |x|^{1-p}.
\]

\textit{Case 2.} Suppose that $R_i\,|x|\geq s_i$, then by the choice of $x_i$, we must have
\[
\Big|\frac{\la R_i\,x,\nu_V(R_i\,x)\rg}{\la x_i,\nu_V(x_i)\rg}\Big|\leq \frac{R_i\,|x|}{|x_i|}\leq |x|.
\]
To summarize, we have 
\[
\Big|\frac{\la R_i\,x,\nu_V(R_i\,x)\rg}{\la x_i,\nu_V(x_i)\rg}\Big|\leq \max\{|x|,|x|^{1-p}\}
\]
for each $x\in R_i^{-1}V$ such that $R_i\,|x|\geq R_0$. Differentiating the mean curvature under dilations of \(V\), we obtain for each $x\in R_i^{-1}\,V$ with $R_i\,|x|>R_0$ that
\begin{align*}
    &(\lp_{R_i^{-1}V}+|h_{R_i^{-1}V}|^2)\,\frac{\la R_i\,x,\nu_V(R_i\,x)\rg}{\la x_i,\nu_V(x_i)\rg}\\
    &=\frac{R_i^2}{\la x_i,\nu_V(x_i)\rg}\,(H_V(R_i\,x)+\la (R_i\,x)^{\tan},\gd^VH_V(R_i\,x)\rg).
\end{align*}
In particular, using the decay assumption of $H_V$ (and its derivatives), together with the fact that $|\la x_i,\nu_V(x_i)\rg|\geq 2^i\,R_i^{1-p}$ for each $i$, the $C^k$ norm of the right hand side of this equation is bounded by $C_k\,2^{-i}\,R_i^{p+\gamma_0+\ve}$ on each compact annulus. Since $p<1$ and $\gamma_0+\ve<-1$, $2^{-i}\,R_i^{p+\gamma_0+\ve}$ converges to zero as $i\to\infty$.

We now take the limit as $i\to\infty$. After passing to a subsequence, $\frac{\la R_i\,x,\nu_V(R_i\,x)\rg}{\la x_i,\nu_V(x_i)\rg}$ converges smoothly on compact subset of $\mathbf{C}_0\setminus \{0\}$ to some function $\psi$. Moreover, after passing to a further subsequence, we may assume that $\frac{x_i}{|x_i|}$ converges to some $\omega \in \Sigma$. It follows that $\psi(\omega)=1$, $|\psi(x)|\leq \max \{|x|,|x|^{1-p}\}$, and $\psi$ solves the equation $\cL_{\mathbf{C}_0}\psi=0$ at each point of $\mathbf{C}_0\setminus \{0\}$.

We now perform mode analysis to $\psi$. Recall that for each $j\geq 0$, we have
\[
\Big(\frac{d^2}{dr^2}+\frac{2m-2}{r}\frac{d}{dr}-\frac{\lambda_j}{r^2}\Big)\,\int_{\Sigma}\psi(r\omega)\,\varphi_j(\omega)\,d\omega=0,
\]
and the function $\int_{\Sigma}\psi(r\omega)\,\varphi_j(\omega)\,d\omega$ has to be a linear combination of $r^{\gamma_j^+}$ and $r^{\gamma_j^-}$. However, $|\psi(x)|\leq \max \{|x|,|x|^{1-p}\}$ then implies $\int_{\Sigma}\psi(r\omega)\,\varphi_j(\omega)\,d\omega=0$ unless $\lambda_j=2m-2$. Hence, we conclude that $\psi$ is homogeneous of degree one and $\psi(x)=\langle A( x),\nu_{\mathbf{C}_0}(x)\rg$ for some $A\in\fs\fo(2m)$. 

We now define a vector field $K(x)=Ax$ on $\bR^{2m}$. On $V\cap \p B_R$, the outward conormal vector is given by $\eta=\frac{\gd^Vr}{|\gd^Vr|}$, and we have $\la K^{\tan},\eta\rg=-\frac{1}{R\,|\gd^V r|}\la x,\nu_V\rg\la K,\nu_V\rg$ on $V\cap \p B_R$. Using $\on{div}_V(K^{\tan})=-H_V\la K,\nu_V\rg$, the divergence theorem implies
\begin{align*}
 &\Big|\int_{V\cap \p B_R}\frac{\la x,\nu_V\rg\la K,\nu_V\rg}{R\,|\gd^V r|}\,d\mu_V\Big|\\
 &\leq C+\int_{V\cap(B_R\setminus B_{R_0})}|H_V|\,|K|\,d\mu_V\\
 &\leq C+C\int_{R_0}^{R}r^{2m-2+\gamma_0+\ve}\,dr
 \leq CR^{2m-1+\gamma_0+\ve}
\end{align*}
for all sufficiently large $R$. Applying this estimate to $R=R_i$, we conclude that
\begin{align*}
 &\Big|\int_{R_i^{-1}V\cap \p B_1}
       \frac{\la R_ix,\nu_V(R_ix)\rg}{\la x_i,\nu_V(x_i)\rg}
       \frac{\la K(x),\nu_V(R_ix)\rg}{|\gd^Vr|\,(R_ix)}\,d\mu\Big|\\
 &\leq \frac{CR_i^{2m-1+\gamma_0+\ve}}{R_i^{2m-2}\,|\la x_i,\nu_V(x_i)\rg|}
\leq C2^{-i}R_i^{p+\gamma_0+\ve},
\end{align*}
which converges to $0$ as $i\to\infty$. Since both $\frac{\la R_ix,\nu_V(R_ix)\rg}{\la x_i,\nu_V(x_i)\rg}$ and $ \la K(x),\nu_V(R_ix)\rg$ converge to $\psi(x)$ as $i\to\infty$, and $R_i^{-1}V\cap \p B_1$ converges smoothly to $\Sigma$. We conclude that $\int_\Sigma\psi^2\,d\mu_\Sigma=0$. This is a contradiction. Hence $r^{p-1}|\la x,\nu_V(x)\rg|\leq C$
for all sufficiently large $r$.
\end{proof}
The following Lemma comes from the work of Simon and Solomon, which allows us to find the horizontal translation to center graph $M$.
\begin{lemma}[Simon--Solomon {\cite[(2.8)--(2.11)]{SimonSolomon}}]
\label{isolated-linear}
Let $R_0>0$ and let $1<p<1-\gamma_0$. Let $\psi$ be a smooth function on $\mathbf C_0\cap\{r>R_0\}$. Suppose that $\sup_{\omega\in\Sigma}r^{-1}|\psi(r\omega)|\to0$ as $r\to\infty$, and that 
\[
 \sup_{\omega\in\Sigma}
 |(D^{\mathbf C_0})^k (\cL_{\mathbf C_0}\psi)|(r\omega)
 \leq C_k\,r^{-1-p-k}.
\]
for every non-negative integer $k$ and real number $r>R_0$. Then there exists $\bar x\in\bR^{2m}$ such that, for every integer
$k\geq0$ and $r\geq4R_0$,
\[
 \sup_{\omega\in\Sigma}\sum_{j=0}^kr^j|(D^{\mathbf C_0})^j
       (\psi-\la\bar x,\nu_{\mathbf C_0}\rg)|(r\omega)
 \leq C_k\,r^{1-p}.
\]
\end{lemma}
\begin{proof}
Since $\gamma_0<1-p<0$, we note that $1-p\neq \gamma_i^{\pm}$ for all $i\geq 0$. Lemma~(2.11) of \cite{SimonSolomon} implies there exists a smooth function $\tilde w$ satisfying $\cL_{\mathbf C_0}\tilde w=\cL_{\mathbf C_0}\psi$ with $|\tilde w|\leq C\,r^{1-p}$ on $\mathbf C_0\cap\{r>2R_0\}$.

For each $i\geq0$, the function
\(
 \tilde h_i(r)=\int_\Sigma(\psi-\tilde w)(r\omega)\varphi_i(\omega)\,d\omega
\)
solves the equation
\[
 \frac{d^2\tilde{h}_i}{dr^2}+\frac{2m-2}{r}\frac{d\tilde{h}_i}{dr}
 -\frac{\lambda_i}{r^2}\tilde{h}_i=0.
\]
Hence, $\tilde{h}_i$ is a linear combination of $r^{\gamma_i^+}$ and
$r^{\gamma_i^-}$. Using Cauchy--Schwartz and the estimate of $\tilde{w}$, we have $$r^{-1}\,|\tilde{h}_i(r)|\leq |\Sigma|^{\frac{1}{2}}\,\sup_{\omega\in\Sigma}r^{-1}\,|\psi(r\omega)|+C\,r^{-p}$$ for each $i\geq 0$. In particular, $r^{-1}|\tilde h_i(r)|\to 0$ as $r\to\infty$ for each $i\geq 0$. On the other hand, for every $i>2m$, we have $\gamma_i^+\geq 1$, and this implies $\tilde{h}_i$ is a multiple of $r^{\gamma_i^-}$ for each $i>2m$. For each $1\leq i\leq 2m$, we have $\gamma_i^+=0$ and $\gamma_i^-<0$. Therefore, there exists some $\bar{x}\in \bR^{2m}$ such that
\(
\langle \bar x,\nu_{\mathbf{C}_0}(\omega)\rangle =\sum_{i=1}^{2m}\varphi_i(\omega)\,\lim_{r\to\infty}\tilde{h}_i(r)
\).
To summarize, for each $i\geq 1$ and each $r\geq 4R_0$, we must have
\begin{align*}
&\int_\Sigma
\big(\psi(r\omega)-\tilde w(r\omega)
      -\langle\bar x,\nu_{\mathbf C_0}(\omega)\rangle\big)\,
\varphi_i(\omega)\,d\omega\\
&\quad=\Big(\frac{r}{4R_0}\Big)^{\gamma_i^-}
\int_\Sigma
\big(\psi(4R_0\,\omega)-\tilde w(4R_0\,\omega)
      -\langle\bar x,\nu_{\mathbf C_0}(\omega)\rangle\big)\,
\varphi_i(\omega)\,d\omega .
\end{align*}
Moreover, since $\tilde{h}_0(r)=O(r^{\gamma_0})$ as $r\to\infty$, we conclude by Parseval's identity that
\begin{align*}
&\int_\Sigma
(\psi-\tilde w-\langle\bar x,\nu_{\mathbf C_0}\rangle)(r\omega)^2\,d\omega\\
&\leq |\tilde h_0(r)|^2
+\Big(\frac{r}{4R_0}\Big)^{2\gamma_0}
\int_\Sigma
(\psi-\tilde w-\langle\bar x,\nu_{\mathbf C_0}\rangle)(4R_0\omega)^2\,d\omega\\
&\leq Cr^{2\gamma_0}.
\end{align*}
for $r\geq 4R_0$. Combining with the estimate of $\tilde{w}$, we conclude that 
\[
\int_\Sigma(\psi-\langle\bar x,\nu_{\mathbf C_0}\rangle)(r\omega)^2\,d\omega
\leq Cr^{2-2p}
\]
for $r\geq 4R_0$. The claim now follows from interior estimates.
\end{proof}

\begin{proposition}\label{prop:s-forced-decay}
There exists $\bar x\in\bR^{2m}$ such that for every $k\geq 0$,
\[
 \sum_{j=0}^kr^j|(D^{\mathbf C_0})^j
       (\psi-\la\bar x,\nu_{\mathbf C_0}\rg)|
 \leq C_k\,r^{1+\gamma_0+\ve}
\]
for all sufficiently large $r$. In particular, $V-\bar{x}$ is the normal graph of some smooth function $\bar{\psi}$ over $\mathbf{C}_0$ outside a compact set, with $|\bar \psi|\leq C\,r^{1+\gamma_0+\ve}$.
\end{proposition}

\begin{proof}
We fix $\omega\in\Sigma$ and $-\frac{\gamma_0+\ve}{2}<p<1$, then for $r>0$, the vector
$\omega+\frac{\partial\psi}{\partial r}(r\omega)\nu_\Sigma(\omega)$
is tangent to $V$ at $y=r\omega+\psi(r\omega)\nu_\Sigma(\omega)$. This implies
\[
 \frac{\partial}{\partial r}\Big(\frac{\psi(r\omega)}r\Big)
 =-\frac{\la y,\nu_V(y)\rg}
         {r^2\la\nu_\Sigma(\omega),\nu_V(y)\rg}.
\]
Using Lemma \ref{lem:radial-decay}, we conclude that
\[
 \Big|\frac{\partial}{\partial r}\Big(\frac{\psi(r\omega)}r\Big)\Big|
 \leq Cr^{-1-p}.
\]
for all $r$ sufficiently large. Since $r^{-1}\psi(r\omega)\to 0$, we conclude that $|\psi(r\omega)|\leq Cr^{1-p}$ for all sufficiently large $r$.

For all sufficiently large $R$, we put
$\psi_R(x)=\frac{1}{R}\psi(Rx)$. On
$\mathbf C_0\cap\{\frac12<r<2\}$, we have $|\psi_R|\leq C\,R^{-p}$. Moreover, the assumption on the mean curvature $H_V(x)$ implies
\[
 |(D^{\mathbf{C}_0})^k(H_{R^{-1}V}(x+\psi_R(x)\nu_{\mathbf C_0}(x)))|\leq C_k\,R^{\gamma_0+\ve}
\]
on $\mathbf C_0\cap\{\frac12<r<2\}$ for all $k\geq 0$. Since $\mathbf{C}_0$ is minimal and $\psi_R\to 0$ smoothly on compact annuli, the interior estimates for the prescribed mean curvature equation give
\[
\sum_{j=0}^{k+2}|(D^{\mathbf{C}_0})^j\psi_R|\leq C_k\,(R^{-p}+R^{\gamma_0+\ve})\leq C_k\,R^{-p}
\]
on $\mathbf{C}_0\cap \{\frac{3}{4}<r<\frac{5}{4}\}$. Writing the equation as
\[
-H_{R^{-1}V}(x+\psi_R(x)\,\nu_{\mathbf{C}_0}(x))=\cL_{\mathbf{C}_0}\psi_R(x)+E(\psi_R),
\]
we then conclude that $|(D^{\mathbf{C}_0})^k(E(\psi_R))|\leq C_k\,R^{-2p}$ on $\mathbf{C}_0\cap \{\frac{3}{4}<r<\frac{5}{4}\}$. Since $2p>-\gamma_0-\ve$, we can write $|(D^{\mathbf C_0})^k\cL_{\mathbf C_0}\psi_R| \leq C_k\,R^{\gamma_0+\ve}$ on $\mathbf{C}_0\cap \{\frac{3}{4}<r<\frac{5}{4}\}$. This implies $|(D^{\mathbf C_0})^k\cL_{\mathbf C_0}\psi|
 \leq C_k\,r^{\gamma_0-1+\ve-k}$ for all sufficiently large $r$. We apply Lemma \ref{isolated-linear} with weight $-\gamma_0-\ve\in(1,1-\gamma_0)$, and hence there exists $\bar x\in\bR^{2m}$ such that
\[
 \sum_{j=0}^k r^j
 |(D^{\mathbf C_0})^j(\psi-\la\bar x,\nu_{\mathbf C_0}\rg)|
 \leq C_k\,r^{1+\gamma_0+\ve}.
\]
In particular, $\psi(r\omega)\to\la\bar x,\nu_\Sigma(\omega)\rg$ as $r\to\infty$. Finally, we have $|R^{-1}\,\bar\psi(Rx)
 -\psi_R(x)+R^{-1}\langle\bar x,\nu_{\mathbf C_0}(x)\rangle|\leq C\,R^{-2}$ on $\mathbf{C}_0\cap \{\frac{3}{4}<r<\frac{5}{4}\}$ for all sufficiently large $R$. The claim for $\bar{\psi}$ follows directly. This completes the proof.
\end{proof}
Next, we apply Proposition \ref{prop:s-forced-decay} to the level set of $M$.
\begin{proposition}\label{prop:rotational-decay}
There exists $\bar x\in\bR^{2m}$ such that the following holds for $\bar M=M-\bar x$. For every $\mu>0$ and $\ve>0$, there exists some $R_0$ large such that $\bar M$ is the normal graph of some smooth function $\bar{w}$ in $\Omega_{\mu,R_0}$, with $|\bar{w}(r\omega,z)|\leq C\,r^{1+\gamma_0+\ve}$. Here, $R_0$ and $C$ may depend on $\mu $ and $\ve$.
\end{proposition}
\begin{proof}
Fix $0<\ve<-1-\gamma_0$. By Proposition \ref{s-simon}\eqref{s-rough}, outside a compact set, $M^{(0)}$ is a normal graph of $w(\cdot,0)$ over $\mathbf C_0$, with
\[
 \lim_{r\to\infty}\sup_{\omega\in\Sigma}
 r^{k-1}|(D^{\mathbf C_0})^k w(r\omega,0)|=0
\]
for every integer $k\geq0$. Moreover, Proposition \ref{s-simon}\eqref{slice-curvature} allows us to apply Proposition \ref{prop:s-forced-decay} to $V=M^{(0)}$. Hence there exists $\bar x\in\bR^{2m}$ such that for $\bar{V}=V-\bar x$, outside a compact subset it is the normal graph of $\bar{w}(r\omega,0)$ with $ |\bar w(r\omega,0)| \leq C\,r^{1+\gamma_0+\ve}$. Note that $w(r\omega,0)\to \la \bar x,\nu_{\Sigma}(\omega)\rg$ as $r\to\infty$, the limit $\bar x$ is independent of $\ve$. 

Fix $\mu>0$ and let \(\bar w\) be the normal graph function of \(\bar M\) given by Proposition \ref{s-simon}\eqref{s-rough}.  Applying Proposition \ref{s-simon}\eqref{s-vertical-decay} to $\bar{M}$, and integrating from $0$ to $z$ gives
\[
|\bar w(r\omega,z)|\leq |\bar w(r\omega,0)|+C\,|z|\,r^{\gamma_0+\ve}\leq C\,r^{1+\gamma_0+\ve}
\]
for $|z|<\mu r$ and $r$ sufficiently large. This completes the proof.
\end{proof}
From now on, we perform the translation by $\bar{x}$ and still denote the minimal graph by $M$. In particular, for every
$\ve,\mu>0$, there exist $C,R_0>0$
such that $ M$ is the normal graph of $w$ over $\mathbf{C}$ in $\Omega_{\mu,R_0}$, with $|w(r\omega,z)|\leq C\,r^{1+\gamma_0+\ve}$.
\section{A Sliding Barrier Argument}\label{sec:barrier}
In this section, we first construct a barrier surface in $\bR^{2m+1}$. For $x\in  U_+$, let $t\in [0,\frac{\pi}{4})$ be determined by $\cos(t)=r^{-1}\sqrt{x_1^2+\cdots+x_m^2}$. For $a>0$, we define a function $G_a:U_+\times \bR\to \bR$ by
\[
G_a(x,z)=r\,(\cos(2t))^{\frac{1}{1-\gamma_0}}+a(r-z)
\]
For each $s\geq 0$, we define $N^{(a,s)}=\{(x,z)\in U_+\times \bR:G_a(x,z)=s\}$. Note that on $N^{(a,s)}$, we have $r^{1-\gamma_0}\cos(2t)=(a(z-r)+s)^{1-\gamma_0}$. We write the unit normal of $N^{(a,s)}$ by $\frac{\gd G_a}{|\gd G_a|}$. Here, $\nabla $ and $\lp$ denote the gradient and Laplacian on $\bR^{2m+1}$.
\begin{proposition}\label{prop:barrier}
    For every $(x,z)\in N^{(a,s)}$ with $z\geq 4r$, we have $H_{N^{(a,s)}}>0$.
\end{proposition}
\begin{proof}
    We fix $(x,z)\in N^{(a,s)}$ with $t>0$. First, a straightforward computation of the gradient of $G_a$ in $\bR^{2m+1}$ gives
    \[
    \gd G_a=(a+(\cos(2t))^{\frac{1}{1-\gamma_0}})\,\frac{\p}{\p r}-\frac{2(\cos(2t))^{\frac{1}{1-\gamma_0}}\tan(2t)}{(1-\gamma_0)r}\frac{\p}{\p t}-a\frac{\p}{\p z}.
    \]
    This implies
    \[
    |\gd G_a|^2=(a+(\cos(2t))^{\frac{1}{1-\gamma_0}})^2+\frac{4(\cos(2t))^{\frac{2}{1-\gamma_0}}\tan^2(2t)}{(1-\gamma_0)^2}+a^2.
    \]
    Moreover, taking the divergence of $\gd G_a$ gives
    \[
    r\,\lp G_a=(2m-1)\frac{\p G_a}{\p r}+\frac{1}{r}\frac{\p^2 G_a}{\p t^2}+\frac{2(m-1)}{r}\cot(2t)\frac{\p G_a}{\p t}.
    \]
    Since $|\gd G_a|^2$ depends only on $t$, we have
    \[
    \frac{1}{2}\frac{\p}{\p t}|\gd G_a|^2=\frac{1}{r}\frac{\p G_a}{\p t}\,\Big(\frac{\p G_a}{\p r}+\frac{1}{r}\frac{\p^2 G_a}{\p t^2}\Big).
    \]
    Here, we are using the fact that $\frac{\p^2 G_a}{\p t\p r}=\frac{1}{r}\frac{\p G_a}{\p t}$. From this, we may compute the mean curvature of $N^{(a,s)}$ by
    \begin{align*}
        &r\,|\gd G_a|^3H_{N^{(a,s)}}\\
        &=r\,|\gd G_a|^2\lp G_a-\frac{r}{2}\,\la \gd |\gd G_a|^2,\gd G_a\rg\\
        &=r\,|\gd G_a|^2\lp G_a-\frac{1}{2r}\frac{\p G_a}{\p t}\frac{\p }{\p t}|\gd G_a|^2\\
        &=\Big((\frac{\p G_a}{\p r})^2+a^2\Big)\,\Big(\frac{\p G_a}{\p r}+\frac{1}{r}\frac{\p^2 G_a}{\p t^2}\Big)\\
        &\qquad +2(m-1)|\gd G_a|^2\Big(\frac{\p G_a}{\p r}+\frac{\cot(2t)}{r}\frac{\p G_a}{\p t}\Big)
    \end{align*}
   Next, we compute that
   \begin{align*}
       \frac{1}{r}\frac{\p^2 G_a}{\p t^2}&=-\frac{2}{1-\gamma_0}\frac{\p }{\p t}\big((\cos(2t))^{\frac{1}{1-\gamma_0}}\tan(2t)\big)\\
       &=-\frac{4}{1-\gamma_0}(\cos(2t))^{\frac{1}{1-\gamma_0}}+\gamma_0(\cos(2t))^{-\frac{1}{1-\gamma_0}}\Big(\frac{1}{r}\frac{\p G_a}{\p t}\Big)^2.
   \end{align*}
   Since $2(m-1)(1-\frac{2}{1-\gamma_0})=-\gamma_0$, this implies
   \begin{align*}
        &r\,|\gd G_a|^3H_{N^{(a,s)}}\\
        &=\Big((\frac{\p G_a}{\p r})^2+a^2\Big)\,\Big((2m-1)a+\big(1-\gamma_0-\frac{4}{1-\gamma_0}\big)\cos(2t)^{\frac{1}{1-\gamma_0}}\Big)\\
        &\qquad +2a\,\Big(\frac{1}{r}\frac{\p G_a}{\p t}\Big)^2\,\big(m-1+\gamma_0+\gamma_0\,a\,\cos(2t)^{-\frac{1}{1-\gamma_0}}\big).
    \end{align*}
    In particular, this identity also extends to $t=0$.

    On $N^{(a,s)}\cap \{z\geq 4r\}$, we have $r(\cos(2t))^{\frac{1}{1-\gamma_0}}=a(z-r)+s\geq 3ar$, and this implies
    \[
    m-1+\gamma_0+\gamma_0\,a\,(\cos(2t))^{-\frac{1}{1-\gamma_0}}\geq m-1+\frac{4}{3}\gamma_0\geq \frac{1}{3}.
    \]
    Moreover, since $1-\gamma_0-\frac{4}{1-\gamma_0}>0$, it follows that
    \[
    r\,|\gd G_a|^3\,H_{N^{(a,s)}}\geq (2m-1)\,a\,\Big((\frac{\p G_a}{\p r})^2+a^2\Big)>0.
    \]
    This completes the proof.
\end{proof}
We will now use the barrier surfaces $N^{(a,s)}$ to improve the asymptotics and the region where the surface is graphical.
\begin{proposition}\label{prop:sliding-barrier}
    Suppose $-1<\ve<-\gamma_0$ and that for some $C_0,R_0>0$, we have $\on{dist}(x,\mathbf{C}_0)\leq C_0\,\rho^{1+\gamma_0+\ve}$ on $M\cap \{|z|\leq 4r,r>R_0\}$. Then $D(M,B_R)\leq C\,R^{1+\ve}$ for every $R\geq 1$.
\end{proposition}
\begin{proof}
    First we note that there exists some constant $C$ such that for every $x\in S(\tau)$ with $\tau\ne 0$, we have $C^{-1}\leq |\tau|^{-1}\,r^{-\gamma_0}\,\on{dist}(x,\mathbf{C}_0)\leq C$. Moreover, since we have
    \[
    r^{1-\gamma_0}\cos(2t)=\sqrt{2}(\cos(t)+\sin(t))r^{-\gamma_0}\on{dist}(x,\mathbf{C}_0),
    \]
    we conclude that $C^{-1}\tau\leq r^{1-\gamma_0}\cos(2t)\leq C\tau$ at each point of $S(\tau)$ with $\tau>0$. Next, we take $(x,z)\in M\cap \{|z|\leq 4r,\,r\geq R_0\}$, then for $x\in S(\tau)$ we must have $|\tau|\leq C\,r^{-\gamma_0}\rho^{1+\gamma_0+\ve}\leq C\,r^{1+\ve}$. If $(x,z)\in M\cap \{r\leq R_0\}$, then we have $\on{dist}(x,\mathbf{C}_0)\leq r$ and hence $|\tau|\leq C\,r^{1-\gamma_0}$. In particular, on $M\cap \{x\in U_+,\,z=4r\}$, we have $r(\cos(2t))^{\frac{1}{1-\gamma_0}}\leq C_1\,(1+z)^{\frac{1+\ve}{1-\gamma_0}}$ for some $C_1>0$.

    Next, we fix some $R\geq 1$ and define $a=2C_1\,R^{\frac{1+\ve}{1-\gamma_0}-1}$. If $(x_i,z_i)$ is a sequence of points in $M$ with $x_i\in \overline{U_+}$ and $4|x_i|\leq z_i$. If $z_i\to\infty$, then every limit of $z_i^{-1}x_i$ is contained in $\mathbf{C}_0$ by Proposition~\ref{s-simon}(\ref{s-simon-sign}). Since, the function $r(\cos 2t)^{\frac{1}{1-\gamma_0}}$ is homogeneous of degree one and extends continuously by zero to $\mathbf C_0$, we have $r(\cos 2t)^{\frac{1}{1-\gamma_0}}\leq\frac{a}{2} z$ on $M\cap \{x\in \overline{U}_+,4r\leq z\}$ for sufficiently large $z$. In particular, we have $G_a\leq -\frac{a}{4}z$ on $M\cap \{x\in \overline{U}_+,4r\leq z\}$ for sufficiently large $z$. 

Set $\Omega=\{(x,z):x\in U_+,\ 4r<z\}$. On $x\in\mathbf C_0$ we have $G_a=a(r-z)\leq0$. Since \(R\geq1\) and \(\frac{1+\varepsilon}{1-\gamma_0}\in(0,1)\), we have $(\frac{1+z}{R})^{\frac{1+\varepsilon}{1-\gamma_0}}
\leq 1+\frac zR$ on $\{z\geq 0\}$. Hence, the choice of \(a\) implies $r(\cos(2t))^{\frac{1}{1-\gamma_0}}
\leq \frac a2(R+z)$ on \(M\cap\{x\in U_+,\,z=4r\}\). Substituting \(z=4r\) gives \(G_a<\frac{aR}{2}\) on $M\cap\{x\in U_+,\ z=4r\}$. Since $G_a\to -\infty$ as $z\to\infty$ on $M\cap \bar \Omega$, we conclude that if $G_a\geq \frac{aR}{2}$ at some point in $M\cap \bar \Omega$, then $G_a$ must attain its maximum $s$ in the interior. In particular, at this point $M$ is tangent to $N^{(a,s)}$, contradicting Proposition \ref{prop:barrier} that $H_{N^{(a,s)}}>0$.

Consequently, on \(M\cap B_R\cap\overline\Omega\) with \(x\in U_+\), we have $r(\cos(2t))^{\frac{1}{1-\gamma_0}}=G_a+a(z-r)<\frac{3aR}{2}.$ Thus, if \(x\in S(\tau)\), then \(\tau\leq C(aR)^{1-\gamma_0}\leq CR^{1+\varepsilon}\). Applying the same argument after interchanging $U_+$ and $U_-$, or reflecting in $z=0$, or both, we conclude that $|\tau|\leq C|z|^{1+\ve}$ on $\{|z|\geq 4r\}$. Together with the estimate on $\{|z|\leq4r\}$, we conclude that $D(M,B_R)\leq CR^{1+\ve}$. This completes the proof.
\end{proof}
\begin{proposition}\label{prop:rough-graphicality}
Suppose $-1<\ve<-\gamma_0$ and $D(M,B_R)\leq C_0\,R^{1+\ve}$ for all $R\geq 1$, then there exist $L\geq 1$ such that $M$ is a normal graph over $\mathbf{C}\cap \{r>L(1+|z|)^{\frac{1+\ve}{1-\gamma_0}}\}$, with the normal graph function $w$ satisfies $ \sum_{j=0}^k r^j|(D^{\mathbf C})^jw|
 \leq C_k(1+\rho)^{1+\ve}r^{\gamma_0}$.
\end{proposition}
\begin{proof}
Let $r_i\to\infty$ and suppose that $|z_i|r_i^{-\frac{1-\gamma_0}{1+\ve}}\to0$. For $x\in S(\tau)$ with $\tau\neq0$, we have $r_i\,x\in S(r_i^{1-\gamma_0}\tau)$. Applying the hypothesis at the point $(r_ix,u(r_ix))\in M$ gives
\[
r_i^{1-\gamma_0}|\tau|
 \leq C_0(1+r_i|x|+|u(r_ix)|)^{1+\ve}.
\]
Since $\frac{1-\gamma_0}{1+\ve}>1$ and $|\tau|$ is bounded away from zero on compact subsets of $U_{\pm}$, Proposition~\ref{s-simon}(\ref{s-simon-sign}) and the preceding inequality give $\frac{u(r_ix)-z_i}{r_i}\to\pm\infty$ locally uniformly on $U_\pm$. This implies there exists a subsequence of $r_i^{-1}(M-z_i\frac{\p}{\p z})$ converges smoothly with multiplicity one to $\mathbf{C}$ on compact subsets of $\{r>0\}$. Consequently, for $L$ sufficiently large and $2r>L(1+|z|)^{\frac{1+\ve}{1-\gamma_0}}$, the surface $r^{-1}(M-z\frac{\partial}{\partial z})$ is a normal graph over $\mathbf C$ in a neighborhood of $\{(x,t):\frac12\leq|x|\leq2,\ |t|\leq\frac12\}$, with $C^1$ norm at most $\frac1{16}$.

Fix a point $(r_0\,\omega_0,z_0)\in \mathbf{C}$ with $r_0>L(1+|z_0|)^{\frac{1+\ve}{1-\gamma_0}}$, the image of $\mathbf{C}\cap B_{\frac{r_0}{4}}((r_0\,\omega_0,z_0))$ under $w$ would be contained in $B_{2\sqrt{r_0^2+z_0^2}}\cap \{\frac{r_0}{2}\leq r\leq 2r_0\}$. Moreover, if $(y,t)\in M\cap B_{2\sqrt{r_0^2+z_0^2}}$ with $(y,t)=(x,t)+w(x,t)\nu_{\mathbf{C}}(x,t)$, we must have $|\tau|\leq D(M,B_{2\rho})$ if $y\in S(\tau)$. In particular, we have $|w|=\on{dist}(y,\mathbf{C}_0)\leq C|\tau|\,|y|^{\gamma_0}\leq C\,r_0^{\gamma_0}\,D(M,B_{2\sqrt{r_0^2+z_0^2}})$. The interior estimate of $w$ then implies
\begin{align*}
\sum_{j=0}^kr_0^j\,|(D^{\mathbf{C}})^jw(r_0\omega_0,z_0)|&\leq C_k\,\sup_{\mathbf{C}\cap B_{\frac{r_0}{4}}(r_0\omega_0,z_0)}|w|\\
&\leq C_k(1+\sqrt{r_0^2+z_0^2})^{1+\ve}\,r_0^{\gamma_0}.
\end{align*}
This proves the desired estimate.
\end{proof}
\section{The Sharp Asymptotic Estimate}\label{sec:sharp-asymptotic}
In this section, we show that the almost sharp asymptotic estimate can be improved to a sharp estimate. 
\begin{proposition}\label{prop:direct-potential-constant}
Let $r_0,C_0>0$ and $0\leq\ve<\min\{\frac18,-1-\gamma_0\}$. Suppose that $\hat w,\hat E$ are smooth on $\mathbf C\cap\{r>0\}$ and satisfy $\cL_{\mathbf C}\hat w=-\hat E$. Assume that $\hat w=0$ for $0<r<r_0$ and $\hat E=0$ for $0<r<r_0(1+|z|)^{\frac{1+\ve}{1-\gamma_0}}$. The following estimates hold for $\omega\in\Sigma$ and $r\geq C(1+|z|)^{\frac{1+\ve}{1-\gamma_0}}$, with $C=C(m,r_0,C_0,\ve)$.
\begin{enumerate}[\rm (i)]
\item\label{direct-potential-affine-estimate}
If $|\hat w|\leq C_0(1+\rho)^{1+\ve}r^{\gamma_0}$ and $|\hat E|\leq C_0(1+\rho)^{2+2\ve}r^{2\gamma_0-3}$, then there exists $a_1\in\bR$ such that
\[
 \big|r^{-\gamma_0}\hat w(r\omega,z)-a_1z\big|
 \leq  C(1+\rho)^{\frac{(1+\ve)(2-\gamma_0)}{1-\gamma_0}}r^{-1}.
\]
\item\label{direct-potential-constant-estimate}
If $\ve=0$, $|\hat w|\leq C_0(1+\rho)^{\frac12}r^{\gamma_0}$ and $|\hat E|\leq C_0(1+\rho)^{\frac32}r^{2\gamma_0-3}$, then there exists $a_2\in\bR$ such that
\[
 \big|r^{-\gamma_0}\hat w(r\omega,z)-a_2\big|
 \leq  C(1+\rho)^{\frac12+\frac1{1-\gamma_0}}r^{-1}.
\]
\end{enumerate}
\end{proposition}
\begin{proof}
Set $h(r,z)=\frac{r^{-\gamma_0}}{|\Sigma|}\int_\Sigma\hat w(r\omega,z)\,d\mu(\omega)$.
Integrating $\cL_{\mathbf C}\hat w=-\hat E$ over $\Sigma$, we obtain that
\[
 \frac{\partial^2 h}{\partial r^2}+\frac{\beta_0+1}{r}\frac{\partial h}{\partial r}
 +\frac{\partial^2 h}{\partial z^2}
 =-\frac{r^{-\gamma_0}}{|\Sigma|}\int_\Sigma\hat E(r\omega,z)\,d\mu(\omega).
\]
Since $h=0$ on $\{0<r<r_0\}$, it extends smoothly and evenly across $r=0$. On $\{0<r<r_0(1+|z|)^{\frac{1+\ve}{1-\gamma_0}}\}$, we have $\int_\Sigma\hat E(r\omega,z)\,d\mu(\omega)=0$. Under the assumption of \eqref{direct-potential-affine-estimate}, we have \(|h(r,z)|\leq C_0(1+\rho)^{1+\ve}\) and \(\frac{r^{-\gamma_0}}{|\Sigma|}|\int_\Sigma\hat E(r\omega,z)\,d\mu(\omega)|\leq C_0(1+\rho)^{2+2\ve}r^{\gamma_0-3}.\) Since $h=0$ on $0<r<r_0$. By Proposition~\ref{prop:particular-solution}(\ref{particular-solution-affine}), there exist $a_1\in\bR$ such that
\[
 |h(r,z)-a_1 z|
 \leq\frac{C(1+\rho)^{1+\ve}}{1+r(1+\rho)^{-\frac{1+\ve}{1-\gamma_0}}}
 \leq C(1+\rho)^{\frac{(1+\ve)(2-\gamma_0)}{1-\gamma_0}}r^{-1}.
\]
Similarly, under the assumption of \eqref{direct-potential-constant-estimate}, we have $|h|\leq C_0(1+\rho)^{\frac12}$ and $\frac{r^{-\gamma_0}}{|\Sigma|}|\int_\Sigma\hat E\,d\mu| \leq C_0(1+\rho)^{\frac32}r^{\gamma_0-3}$. Proposition~\ref{prop:particular-solution}(\ref{particular-solution-constant}) gives some $a_2\in \bR$ with
\[
 |h-a_2|\leq C(1+\rho)^{\frac12+\frac1{1-\gamma_0}}r^{-1}.
\]
Since $\cL_{\mathbf C}(r^{\gamma_0}h)=-\frac1{|\Sigma|}\int_\Sigma\hat E\,d\mu$, the functions $\hat w-r^{\gamma_0}h$ and $\hat E-\frac1{|\Sigma|}\int_\Sigma\hat E\,d\mu$ satisfy the same assumption of the Proposition for both \eqref{direct-potential-affine-estimate} and \eqref{direct-potential-constant-estimate} by enlarging $C_0$ if necessary. Hence, in the rest of the proof, we assume $\int_\Sigma\hat w\,d\mu=\int_\Sigma\hat E\,d\mu=0$ for every $r,z$.

The Poinc\'are inequality implies $(2m-2)\int_\Sigma\hat w^2\,d\mu \leq\int_\Sigma|\nabla^\Sigma\hat w|^2\,d\mu$. At every $(r,z)$ where $\int_\Sigma\hat w^2\,d\mu>0$ we have
\begin{align*}
 &\Big(\int_\Sigma\hat w^2\,d\mu\Big)^{\frac12}
 \Big(\frac{\partial^2}{\partial r^2}
      +\frac{2m-2}{r}\frac{\partial}{\partial r}
      +\frac{\partial^2}{\partial z^2}\Big)
 \Big(\int_\Sigma\hat w^2\,d\mu\Big)^{\frac12}\\
 &\geq\int_\Sigma\hat w\Big(\frac{\partial^2\hat w}{\partial r^2}
       +\frac{2m-2}{r}\frac{\partial\hat w}{\partial r}
       +\frac{\partial^2\hat w}{\partial z^2}\Big)\,d\mu\\
 &=\frac1{r^2}\int_\Sigma
 \big(|\nabla^\Sigma\hat w|^2-(2m-2)\hat w^2\big)\,d\mu
     -\int_\Sigma\hat w\hat E\,d\mu\\
 &\geq-\Big(\int_\Sigma\hat w^2\,d\mu\Big)^{\frac12}
          \Big(\int_\Sigma\hat E^2\,d\mu\Big)^{\frac12}.
\end{align*}
On the support of $\hat E$ we have
$(1+\rho)^{\frac{1+\ve}{1-\gamma_0}}
\leq r^{\frac{1+\ve}{1-\gamma_0}}+(1+|z|)^{\frac{1+\ve}{1-\gamma_0}}\leq Cr$. The assumption for $|\hat E|$ under \eqref{direct-potential-affine-estimate} gives $$\sup_{\omega\in\Sigma}|\hat E(r\omega,z)| \leq C r^{\gamma_0-3} (1+\rho^2)^{\frac{(1+\ve)(2-\gamma_0)}{2(1-\gamma_0)}} $$
for every $r>0$. We define a function $f(r,z)=2C r^{\gamma_0-1}
 (1+\rho^2)^{\frac{(1+\ve)(2-\gamma_0)}{2(1-\gamma_0)}}$ under the assumption of \eqref{direct-potential-affine-estimate} and $f(r,z)=2C r^{\gamma_0-1}
 (1+\rho^2)^{\frac{1}{4}+\frac{1}{2(1-\gamma_0)}}$ under the assumption of \eqref{direct-potential-constant-estimate}. We have $0<\frac{(1+\ve)(2-\gamma_0)}{2(1-\gamma_0)}<\frac78$ and $0<\frac{1}{4}+\frac{1}{2(1-\gamma_0)}<\frac{7}{8}$. Hence, in either case we have
\begin{align*}
 &\Big(\frac{\partial^2}{\partial r^2}
       +\frac{2m-2}{r}\frac{\partial}{\partial r}
       +\frac{\partial^2}{\partial z^2}\Big)f(r,z)\\
 &\leq \frac{f}{r^2}\cdot\Big(3-2m-\beta_0+\frac{7}{4}
 \frac{(\beta_0+1)r^2}{1+\rho^2}
 \Big)\\
 &\leq -\frac{f}{r^2}< -\Big(\int_\Sigma\hat E^2\,d\mu\Big)^{\frac12}.
\end{align*}
We define a function $g(r,z)=((\int_{\Sigma}\hat w(r\omega,z)^2\,d\omega)^{\frac{1}{2}}-f(r,z))_+$, then it follows that we have $(\frac{\partial^2}{\partial r^2}+\frac{2m-2}{r}\frac{\partial}{\partial r}+\frac{\partial^2}{\partial z^2})g(r,z)\geq 0$ and $g=0$ for $r<r_0$. By \cite[Lemma (3.5)]{Simon}, the function $R^{-2m}\int_{\{r>0,\rho<R\}}g\,r^{2m-2}\,dr\,dz$ is monotone increasing in $R$. For $R\geq 1$, the estimate of $\hat{w}$ implies that $R^{-2m}\int_{\{r>0,\rho<R\}}g\,r^{2m-2}\,dr\,dz$ is bounded by $C\,R^{1+\ve+\gamma_0}$ under the assumption of \eqref{direct-potential-affine-estimate}, and by $C\,R^{\frac{1}{2}+\gamma_0}$ under the assumption of \eqref{direct-potential-constant-estimate}. Sending $R\to\infty$ gives $g(r,z)=0$ for all $r>0$. Hence, under the assumption of \eqref{direct-potential-affine-estimate} we have
\[
 \Big(\int_\Sigma\hat w(r\omega,z)^2\,d\mu(\omega)\Big)^{\frac12}
 \leq C r^{\gamma_0-1}(1+\rho)^{\frac{(1+\ve)(2-\gamma_0)}{1-\gamma_0}},
\]
and  under the assumption of \eqref{direct-potential-constant-estimate}, we have
\[
 \Big(\int_\Sigma\hat w(r\omega,z)^2\,d\mu(\omega)\Big)^{\frac12}
 \leq C r^{\gamma_0-1}(1+\rho)^{\frac12+\frac1{1-\gamma_0}}.
\]
Fix a point $(r\omega,z)\in \mathbf{C}$, we may conclude that
\[
 \int_{\mathbf C\cap B_{\frac r4}((r\omega,z))}\hat w^2\,d\mu
 \leq C\Big(\frac r2\Big)^2\Big(\frac{5r}{4}\Big)^{2m-2}r^{2\gamma_0-2}
 (1+\rho)^{\frac{2(1+\ve)(2-\gamma_0)}{1-\gamma_0}}
\]
under the assumption of \eqref{direct-potential-affine-estimate}, and
\[
 \int_{\mathbf C\cap B_{\frac r4}((r\omega,z))}\hat w^2\,d\mu
 \leq C\Big(\frac r2\Big)^2\Big(\frac{5r}{4}\Big)^{2m-2}r^{2\gamma_0-2}
 (1+\rho)^{1+\frac{2}{1-\gamma_0}}
\]
under the assumption of \eqref{direct-potential-constant-estimate}. The interior estimate for $\cL_{\mathbf C}\hat w=-\hat E$ gives
\[
 |\hat w(r\omega,z)|\leq
 C\Big(\frac1{r^{2m}}\int_{\mathbf C\cap B_{\frac r4}((r\omega,z))}
                    \hat w^2\,d\mu\Big)^{\frac12}
 +C r^2\sup_{\mathbf C\cap B_{\frac r4}((r\omega,z))}|\hat E|.
\]
This proves the Proposition.
\end{proof}
\begin{proposition}\label{prop:away-from-spine}
    Suppose that $0\leq \ve<\min\{\frac{1}{8},-1-\gamma_0\}$ and $D(M,B_R)\leq CR^{1+\ve}$ for $R\geq 1$. Then there exists $L,C\geq 1$ and $a_1\in \bR$ such that on $\{r>L(1+|z|)^{\frac{1+\ve}{1-\gamma_0}}\}$, $M$ is a normal graph over $\mathbf{C}$, with the normal graph function $w$ satisfies
    $$|w-a_1z\,r^{\gamma_0}|\leq C(1+\rho)^{\frac{(1+\ve)(2-\gamma_0)}{1-\gamma_0}}\,r^{\gamma_0-1}.$$
\end{proposition}
\begin{proof}
By Proposition \ref{prop:rough-graphicality}, we have $\sum_{k=0}^2r^k |(D^{\mathbf{C}})^kw|\leq C(1+\rho)^{1+\ve}r^{\gamma_0}$ on $\{r>L(1+|z|)^{\frac{1+\ve}{1-\gamma_0}}\}$. By increasing $L$ we may assume $\sum_{k=0}^2r^{k-1}|(D^{\mathbf{C}})^kw|\leq \frac{1}{4}$ on $\mathbf{C}\cap \{r>L(1+|z|)^{\frac{1+\ve}{1-\gamma_0}}\}$.
We may write the minimal surface equation over $\mathbf{C}$ as $\cL_{\mathbf{C}}w+E(w)=0$, with
\begin{align*}
|E(w)|&\leq \frac{C}{r}(r^{-1}|w|+|\gd^{\mathbf{C}}w|)\cdot (r^{-1}|w|+|\gd^{\mathbf{C}}w|+r\,|(D^{\mathbf{C}})^2w|)\\
&\leq C(1+\rho)^{2+2\ve}r^{2\gamma_0-3}.
\end{align*}
Next, we fix some $R>2L$ and we fix a smooth function $\zeta:[0,\infty)\to [0,1]$ with $\zeta=0$ on $[0,1]$ and $\zeta=1$ on $[2,\infty)$. We define $\chi(r,z)=\zeta(R^{-1}r(1+z^2)^{-\frac{1+\ve}{2(1-\gamma_0)}})$. In particular, $w$ is defined on the support of $\chi$. Moreover, any derivative of $\chi$ is nonzero only on the region
\[
R(1+z^2)^{\frac{1+\ve}{2(1-\gamma_0)}}\leq r\leq 2R(1+z^2)^{\frac{1+\ve}{2(1-\gamma_0)}}.
\]
In particular, we have $r^{1-\gamma_0}\leq C(1+|z|)^{1+\ve}$ and $r\leq 2R(1+|z|)$. This implies for all $r>0$, we have $|\frac{\p\chi}{\p r}|+|\frac{\p \chi}{\p z}|\leq C\,r^{-1}$ and $|\frac{\p^2\chi}{\p r^2}|+|\frac{\p^2 \chi}{\p z^2}|+|\frac{\p^2\chi}{\p r\p z}|\leq C\,r^{-2}$.

We now define $\hat{w}=\chi\cdot w$ on $\mathbf{C}\cap \{r>L(1+|z|)^{\frac{1+\ve}{1-\gamma_0}}\}$ and extend by zero over $\on{reg}(\mathbf{C})$. Proposition \ref{prop:rough-graphicality} implies that $|\hat{w}|\leq C(1+\rho)^{1+\ve}\,r^{\gamma_0}$. It follows that $\hat{w}$ solves the equation
\(
\cL_{\mathbf{C}}\hat{w}+\hat{E}=0
\)
on $\mathbf{C}\cap \{r>0\}$, where 
\begin{align*}
    \hat{E}=\chi E-2\frac{\p \chi}{\p r}\frac{\p w}{\p r}-2\frac{\p \chi}{\p z}\frac{\p w}{\p z}-\Big(\frac{\p^2\chi}{\p r^2}+\frac{2m-2}{r}\frac{\p\chi}{\p r}+\frac{\p^2\chi}{\p z^2}\Big)w.
\end{align*}
On the support of the derivative of $\chi$, we have
\begin{align*}
    |\hat{E}-\chi E|&\leq C\,r^{-1} \Big(\big|\frac{\p w}{\p r}\big|+\big|\frac{\p w}{\p z}\big|\Big)+C\,r^{-2}\,|w|\\
    &\leq C(1+\rho)^{1+\ve}r^{\gamma_0-2}\\
    &\leq C(1+\rho)^{2+2\ve}r^{2\gamma_0-3}.
\end{align*}
This implies that $|\hat{E}|\leq C\,(1+\rho)^{2+2\ve}r^{2\gamma_0-3}$ for each $r>0$. Moreover, both $\hat{w}$ and $\hat{E}$ vanish on $\{r\leq R(1+|z|^2)^{\frac{1+\ve}{2(1-\gamma_0)}}\}$.

Applying Proposition \ref{prop:direct-potential-constant}\eqref{direct-potential-affine-estimate} to $\hat{w}$ and $\hat{E}$ gives the desired estimate. Here, we are using that $w=\hat{w}$ on $\{r\geq L(1+|z|)^{\frac{1+\ve}{1-\gamma_0}}\}$ by increasing $L$ if necessary. This completes the proof.
\end{proof}
\begin{proposition}\label{prop:sharp-asymptotics}
    We have $D(M,B_R)\leq CR$ for all sufficiently large $R$. Moreover, there exists $L\geq 1$ with the following properties. In $\big\{(x,z)\in\mathbf{C}:
 r>L(1+|z|)^{\frac{1}{1-\gamma_0}}\big\}$, $M$ is the normal graph of $w$ with $ \sum_{j=0}^k r^j\,|(D^{\mathbf C})^jw|
 \leq C_k(1+\rho)\,r^{\gamma_0}$ for all $(x,z)\in \mathbf{C}\cap \{r>L(1+|z|)^{\frac{1}{1-\gamma_0}}\}$. Moreover, there exists $a_1>0$ such that $$|w-a_1z\,r^{\gamma_0}|\leq C\,(1+\rho)^{\frac{2-\gamma_0}{1-\gamma_0}}\,r^{\gamma_0-1}.$$
 For each $\mu>0$, there exist $C,R_0>0$ such that
 \[
 \Big|r^{-\gamma_0}\frac{\p w}{\p z}(r\omega,z)-a_1\Big|\leq C\,r^{\frac{1}{1-\gamma_0}-1}
 \]
 for every $\omega\in\Sigma$, $|z|<\mu r$ and $r>R_0$.
\end{proposition}
\begin{proof}
    We first fix $0<\ve<\min \{\frac{1}{8},-1-\gamma_0\}$. For $(y,z)\in M$ with $|z|\leq 4|y|$ and $|y|$ sufficiently large, we write $y=r\omega+w(r\omega,z)\nu_{\Sigma}(\omega)$ with $r\leq |y|\leq 2r$. In particular, we have $r\leq (|y|^2+z^2)^{\frac{1}{2}}\leq 9 r$ and we have $|w(r\omega,z)|\leq C\,r^{1+\gamma_0+\ve}$. Therefore, we have $\on{dist}(y,\mathbf{C}_0)\leq |w(r\omega,z)|\leq C\,r^{1+\gamma_0+\ve}$ and Proposition \ref{prop:sliding-barrier} implies $D(M,B_R)\leq C\,R^{1+\ve}$ for all $R\geq 1$. If $r$ is sufficiently large we would have $r>L(1+8r)^{\frac{1+\ve}{1-\gamma_0}}$. Since $|z|\leq 8r$ and $\frac{(1+\ve)(2-\gamma_0)}{1-\gamma_0}<2$, Proposition \ref{prop:away-from-spine} gives
    \[
    |w(r\omega,z)|\leq C\,r^{1+\gamma_0}+C\,r^{\gamma_0-1+\frac{(1+\ve)(2-\gamma_0)}{1-\gamma_0}}\leq C\,r^{1+\gamma_0}.
    \]
    Proposition \ref{prop:sliding-barrier} with $\ve=0$ now implies $D(M,B_R)\leq CR$. Moreover, Proposition \ref{prop:rough-graphicality} implies $\sum_{j=0}^kr^j|(D^{\mathbf{C}})^jw|\leq C_k(1+\rho)r^{\gamma_0}$ over $\{r\geq L(1+|z|)^{\frac{1}{1-\gamma_0}}\}$. Applying Proposition \ref{prop:away-from-spine} again with $\ve=0$ gives some $a_1\in \bR$ such that 
\[
|r^{-\gamma_0} w-a_1z|\leq C\,(1+\rho)^{\frac{2-\gamma_0}{1-\gamma_0}}\,r^{-1}
\]
on $\{r\geq L(1+|z|)^{\frac{1}{1-\gamma_0}}\}$ by increasing $L$ if necessary.

Fix $\mu>0$ and consider $(r\omega,z)$ with $r>L(1+|z|)^{\frac{1}{1-\gamma_0}}$ and $|z|<\mu r$. For
$(y,t)\in\mathbf C\cap B_{\frac r4}((r\omega,z))$, we have
$|y|\geq \frac{3r}{4}$ and $|t|\leq(\mu+\frac14)r$.
Hence, for $r$ sufficiently large, we have $ L(1+|t|)^{\frac1{1-\gamma_0}}
 \leq L\big(1+(\mu+\frac14)r\big)^{\frac1{1-\gamma_0}}
 <\frac{3r}{4}\leq |y|.$ This implies on $\mathbf C\cap B_{\frac r4}((r\omega,z))$,
we have
\(
 \big|w(y,t)-a_1t|y|^{\gamma_0}\big|
 \leq Cr^{\gamma_0+\frac{1}{1-\gamma_0}}
\) and $|(\cL_{\mathbf{C}}w)(y,t)|\leq C_{\mu}\,r^{2\gamma_0-1}$. Since  $\cL_{\mathbf C}(a_1zr^{\gamma_0})=0$, the interior gradient estimate on $\mathbf C\cap B_{\frac r4}((r\omega,z))$ gives
\begin{align*}
 &\Big|\frac{\partial w}{\partial z}(r\omega,z)-a_1r^{\gamma_0}\Big|\\
 &\leq C\,r^{-1}\sup_{\mathbf C\cap B_{\frac r4}((r\omega,z))}\big|w(y,t)-a_1t|y|^{\gamma_0}\big|+\,Cr\sup_{\mathbf C\cap B_{\frac r4}((r\omega,z))}|\cL_{\mathbf C}w|\\
 &\leq C\,r^{-1+\gamma_0+\frac{1}{1-\gamma_0}}+Cr^{2\gamma_0}\\
 &\leq C\,r^{\gamma_0+\frac{1}{1-\gamma_0}-1}.
\end{align*}
Finally, we fix $\omega\in\Sigma$ and set $y=r\omega+w(r\omega,0)\nu_\Sigma(\omega)$. Differentiating $u(r\omega+w(r\omega,z)\nu_{\Sigma}(\omega))=z$ at $z=0$ gives
\[
1=\la \gd^{\bR^{2m}}u(y),\nu_{\Sigma}(\omega)\rg \frac{\p w}{\p z}(r\omega,0).
\]
Since $r\leq |y|\leq2r$ for sufficiently large $r$, Proposition
\ref{s-simon}\eqref{s-simon-growth} with $\ve=\frac14$ and the positivity of $\frac{\p w}{\p z}$ give $\frac{\p w}{\p z}(r\omega,0)\geq C^{-1}r^{\gamma_0-\frac{1}{4}}$. Since $\frac{1}{1-\gamma_0}<\frac12$, for $r$ sufficiently large this implies $a_1\geq C^{-1}r^{-\frac14}-Cr^{-\frac12}>0$.
This completes the proof.
\end{proof}
From now on, by scaling $M$, we may assume that $a_1=1$ in Proposition \ref{prop:sharp-asymptotics}. 
\begin{proposition}\label{prop:level-scale}
Let $r_i\to\infty$ and $\frac{z_i}{r_i^{1-\gamma_0}}\to\lambda$. Then $r_i^{-1}(M-z_i\frac{\partial}{\partial z})\to S(\lambda)\times\bR$ smoothly with multiplicity one on compact subsets of $\{r>0\}$. Moreover, $|u(x)|\leq C(1+|x|)^{1-\gamma_0}$ for every $x\in\bR^{2m}$.
\end{proposition}
\begin{proof}
    The level set $M^{(z_i)}$ is a normal graph over $\mathbf{C}_0\cap \{r>L(1+|z_i|)^{\frac{1}{1-\gamma_0}}\}$. We fix $\omega\in\Sigma$ and set $R_i=r_i+L\,(1+|z_i|)^{\frac{1}{1-\gamma_0}}$ and $x_i=R_i\omega+w(R_i\omega,z_i)\,\nu_{\Sigma}(\omega)$. It follows that $x_i\in M^{(z_i)}$. Since $z_i\,r_i^{-(1-\gamma_0)}\to \lambda$, we have $r_i\leq R_i\leq \,Cr_i$. Proposition~\ref{prop:sharp-asymptotics} gives $|w(R_i\omega,z_i)|\leq C(1+R_i+|z_i|)R_i^{\gamma_0}\leq Cr_i$. Since $|x_i|^2=R_i^2+w(R_i\omega,z_i)^2$, we may pass to a subsequence such that $r_i^{-1}{|x_i|}\to R>0$. Applying Proposition~\ref{s-simon}(\ref{translated-limits}) at $(x_i,z_i)$, we obtain, along a further subsequence,
    \(
     r_i^{-1}(M-z_i\frac{\partial}{\partial z})\to S(\tau)\times\bR
    \)
    smoothly with multiplicity one on compact subsets of $\{r>0\}$ for some
    $\tau\in\bR$.

    Fix $\Lambda$ sufficiently large, we then have $r_i^{-1}w(\Lambda r_i\omega,z_i)\to\Psi_\tau(\Lambda)$, with the normalization $\Psi_0=0$. Applying Proposition~\ref{prop:sharp-asymptotics} at $(\Lambda r_i\omega,z_i)$ gives
    \[
 |\Lambda^{-\gamma_0}r_i^{-1}w(\Lambda r_i\omega,z_i)
       -z_i\,r_i^{-(1-\gamma_0)}|
 \leq{C \Lambda^{-1}}r_i^{-(2-\gamma_0)}
 ({1+\sqrt{\Lambda^2r_i^2+z_i^2}})^{
 \frac{2-\gamma_0}{1-\gamma_0}}.
\]
    Sending $i\to\infty$, we obtain $|\Lambda^{-\gamma_0}\Psi_\tau(\Lambda)-\lambda| \leq\frac{C}{\Lambda}|\lambda|^{\frac{2-\gamma_0}{1-\gamma_0}}$. Sending $\Lambda \to\infty$ and using $\Lambda^{-\gamma_0}\Psi_\tau(\Lambda)\to\tau$, we conclude that $\tau=\lambda$. Since the same argument applies to every subsequence, the asserted convergence follows.

   Finally, we choose $\Lambda>0$ large such that $S(\Lambda)$ and $S(-\Lambda)$ are disjoint from $\bar{B}_1(0)$. If $|x_i|=r_i\to\infty$ and $u(x_i)=\pm \Lambda \,r_i^{1-\gamma_0}$, passing to a subsequence so that $x_i/r_i\to y$. The translated limit gives $y\in S(\pm \Lambda)\cap\partial B_1(0)$, which is a contradiction. Thus $u(\partial B_r(0))$ does not contain $\pm \Lambda\,r^{1-\gamma_0}$ for all large $r$. By Proposition~\ref{s-simon}(\ref{s-simon-sign}), we have $u(r e_{m+1})<0<u(r e_1)$. Hence, $u(\partial B_r(0))$ must be a closed interval containing zero, and we conclude that $\max_{|x|=r}|u(x)|<\Lambda r^{1-\gamma_0}$. This completes the proof.
\end{proof}
\section{Comparison with the BDG Solution}\label{sec:bdg}
In this section, we complete the proof of Theorem \ref{main}. We first normalize the Bombieri--De Giorgi--Giusti solution.
\begin{lemma}\label{lem:comparison-reference}
For each $m\geq4$ the Bombieri--De Giorgi--Giusti graph $M_{\mathrm{BDG}}=\{(x,u_{\mathrm{BDG}}(x)):x\in\bR^{2m}\}$ up to scaling, can be written as a normal graph over $\mathbf{C}$ on $r>L(1+|z|)^{\frac{1}{1-\gamma_0}}$. Its normal graph function
$w_{\mathrm{BDG}}(r,z)$ is odd in $z$ and satisfies $\sum_{j=0}^4\,r^j|(D^{\mathbf{C}})^jw_{\on{BDG}}|\leq C(1+\rho)r^{\gamma_0}$.
\end{lemma}
\begin{proof}
    The construction of Bombieri--De Giorgi--Giusti implies that $u_{\on{BDG}}$ is $O(m)\times O(m)$ invariant and satisfies
    \[
    u_{\on{BDG}}(x_1,\cdots,x_m,x_{m+1},\cdots,x_{2m})=-u_{\on{BDG}}(x_{m+1},\cdots,x_{2m},x_1,\cdots,x_m).
    \]
    This implies the normal graph function $w_{\on{BDG}}$ is independent of $\omega$ and satisfies $w_{\mathrm{BDG}}(r,z)=-w_{\mathrm{BDG}}(r,-z)$. Moreover, we have $\{u_{\on{BDG}}=0\}=\mathbf{C}_0$. Applying Proposition \ref{prop:sharp-asymptotics} to $M_{\on{BDG}}$ (after scaling such that $a_1=1$) gives $\sum_{j=0}^4\,r^j|(D^{\mathbf{C}})^jw_{\on{BDG}}|\leq C(1+\rho)r^{\gamma_0}$.  This completes the proof.
\end{proof}
\begin{lemma}\label{lem:comparison-geometry}
    Outside a compact set, $M$ is a normal graph of some function $\mathfrak{w}$ over $M_{\on{BDG}}$ with $r^{-\gamma_0}|\mathfrak{w}|\leq C(1+\rho)$ and $r^{-1}|\mathfrak{w}|\to 0$ uniformly as $r\to\infty$. For $r>2L(1+|z|)^{\frac{1}{1-\gamma_0}}$ and $x=r\omega+w_{\on{BDG}}(r,z)\nu_{\Sigma}(\omega)$, we have
    \[
    \frac{1}{2}|\mathfrak{w}(x,z)|\leq |w(r\omega,z)-w_{\on{BDG}}(r,z)|\leq 2|\mathfrak{w}(x,z)|
    \]
\end{lemma}
\begin{proof}
    By Proposition \ref{prop:level-scale}, we know that $|z|\leq C(1+r)^{1-\gamma_0}$ on both $M$ and $M_{\on{BDG}}$. Hence $r\geq C^{-1}(1+\rho)^{\frac{1}{1-\gamma_0}}$ for all sufficiently large $\rho$. Let $(x_i,z_i)\in M\cup M_{\on{BDG}}$ with $r_i=|x_i|\to\infty$. Passing to a subsequence, we may assume that $z_i\,r_i^{-(1-\gamma_0)}\to \lambda$ and $r_i^{-1}\,x_i\to y$, and Proposition \ref{prop:level-scale} implies that both $r_i^{-1}(M-z_i\frac{\p}{\p z})$ and $r_i^{-1}(M_{\on{BDG}}-z_i\frac{\p}{\p z})$ converge smoothly with multiplicity one on compact subsets of $\{r>0\}$ to $S(\lambda)\times \bR$.
    
    In particular, around the point $(y,0)$, the rescaled surface $r_i^{-1}(M-z_i\frac{\p}{\p z})$ is a normal graph over $r_i^{-1}(M_{\on{BDG}}-z_i\frac{\p}{\p z})$ with the graph function tending to zero in $C^2$ as $i\to\infty$. This implies around $\{r=r_i,z=z_i\}$, $M$ is a normal graph over $M_{\on{BDG}}$ of some function $\mathfrak{w}$ with $r_i^{-1}\,|\mathfrak w|\to 0$ as $i\to\infty$. Since $r_i,z_i$ are taken arbitrary, we conclude that $M$ is the normal graph of $\mathfrak{w}$ over $M_{\on{BDG}}$ outside a compact set, with $r^{-1}|\mathfrak{w}|\to 0$.

    Next, we fix a point $(x,z)\in M_{\on{BDG}}$ with $x=r\omega+w_{\on{BDG}}(r,z)\nu_{\Sigma}(\omega)$ and $r>2L(1+|z|)^{\frac{1}{1-\gamma_0}}$. For $|x|$ sufficiently large we have $r\leq |x|\leq 2r$. Let $\kappa>0$ be a constant that is sufficiently small, and we set $s$ to be the signed distance to $\mathbf{C}$ on $B_{\frac{\kappa r}{2}}((r\omega,z))$. We extend the function $w$ to $B_{\frac{\kappa r}{2}}((r\omega,z))$ by pulling back through the nearest point projection to $\mathbf{C}$. For $\kappa$ sufficiently small, we may assume that $|\gd s-\nu_{\Sigma}(\omega)|\leq \frac{1}{8}$ in $B_{\frac{\kappa r}{2}}((r\omega,z))$. By Proposition \ref{prop:sharp-asymptotics} and Lemma \ref{lem:comparison-reference}, by increasing $L$ is necessary, we may assume $|\gd^{\mathbf{C}}w|\leq \frac{1}{16}$ on $\mathbf{C}\cap B_{\kappa r}((r\omega,z))$ and $|\la \nu_{\Sigma}(\omega),\nu_{\on{BDG}}(x,z)\rg|\geq \frac{3}{4}$. For every $t$ between $0$ and $\mathfrak{w}(x,z)$, we have $(x,z)+t\,\nu_{M_{\on{BDG}}}(x,z)$ is contained in $B_{\frac{\kappa r}{2}}(r\omega,z)$, and
    \[
    \frac{1}{2}\leq \Big|\frac{d}{dt}(s-w)((x,z)+t\,\nu_{M_{\on{BDG}}}(x,z))\Big|\leq 2.
    \]
    Since $(s-w)(x,z)=w_{\on{BDG}}(r,z)-w(r\omega,z)$ and $(s-w)((x,z)+\mathfrak{w}(x,z)\,\nu_{M_{\on{BDG}}}(x,z))=0$, the mean value theorem implies that
    \[
    \frac{1}{2}\leq \frac{|w(r\omega,z)-w_{\on{BDG}}(r,z)|}{|\mathfrak{w}(x,z)|}\leq 2.
    \]
In particular, we have $|\mathfrak{w}(x,z)|\leq C(1+\rho)|x|^{\gamma_0}$ by Proposition \ref{prop:sharp-asymptotics} and Lemma \ref{lem:comparison-reference}. If $|x|\leq 4L(1+|z|)^{\frac{1}{1-\gamma_0}}$, then we have $|\mathfrak{w}|=o(|x|)$ and $|x|^{-\gamma_0}|\mathfrak{w}(x,z)|\leq |x|^{1-\gamma_0}\leq C(1+|z|)$. This completes the proof.
\end{proof}
Let $\mathfrak w$ denote the normal graph function in Lemma~\ref{lem:comparison-geometry}. Moreover, we set $\varepsilon_0=-\frac{1+\gamma_0}{4(1-\gamma_0)}>0$.

\begin{lemma}\label{lem:comparison-barrier}
We fix $p\in[-1,2]$ and let $\mu>0$ be sufficiently large. Suppose that $|\mathfrak w|\leq Cr^{\gamma_0-\varepsilon_0}\,\rho^p$ on $M_{\rm BDG}\cap\{|z|=\mu r\}$ outside a compact set. Then after increasing $C$ if necessary, we have $|\mathfrak w|\leq Cr^{\gamma_0-\varepsilon_0}\rho^p$ on $M_{\rm BDG}\cap\{|z|\geq \mu r\}$ outside a compact set.
\end{lemma}
\begin{proof}
    We set $a=\gamma_0-\ve_0$ with $0<\ve_0\leq \frac{1}{12}$, and let $F_a$ be given by Lemma~\ref{HS-radial-powers} and extend it vertically to $\bR^{2m+1}\setminus \{r=0\}$. In the following, we consider the restriction of $F_a$ on $M_{\on{BDG}}$ outside a compact subset and write $\cL_{M_{\on{BDG}}}=\Delta_{M_{\rm BDG}}+|h_{M_{\rm BDG}}|^2$. The smooth convergence in Proposition~\ref{prop:level-scale} gives $\cL_{M_{\on{BDG}}}F_a\leq -\frac{\ve_0}{8}r^{a-2}$ for $r$ sufficiently large. The identity $\rho\,\Delta_{M_{\rm BDG}}\rho=2m-|\nabla^{M_{\on{BDG}}}\rho|^2$ gives, for $-1\leq p\leq 2$, we have
    \[
    \cL_{M_{\on{BDG}}}(F_a\,\rho^p)\leq \rho^p\,\cL_{M_{\on{BDG}}}F_a+C\,\frac{r}{\rho}\,r^{a-2}\,\rho^p\leq -\frac{\ve_0}{16}\,r^{a-2}\,\rho^p
    \]
    on $\{|z|\geq \mu r,\,\rho\geq R_0\}$, provided $\mu$ and $R_0$ are sufficiently large. Here, we are also using that $\frac{r}{\rho}\leq\mu^{-1}$ on $|z|\geq\mu r$, and Proposition~\ref{prop:level-scale} implies $r\geq C^{-1}\rho^{\frac{1}{1-\gamma_0}}$ for $\rho$ sufficiently large.

    Let $C_0>0$ be a large constant to be determined later. For each $\kappa\geq0$, we define a smooth function $f_{\kappa}$ on $M_{\on{BDG}}\cap\{r>0\}$ by $f_\kappa=F_a\,(C_0\,\rho^p+\kappa\,\rho^2)$. With $r>0$ fixed, we have $r|h_{M_{\rm BDG}}|+r^2|D^{M_{\rm BDG}} h_{M_{\rm BDG}}|\leq C$, and $r|\nabla^{M_{\rm BDG}} f_\kappa|+r^2|(D^{M_{\rm BDG}})^2 f_\kappa|\leq C f_\kappa$. This implies there exists some $C$ independent of $\kappa$ and $C_0$ such that \(|E_{\on{BDG}}(\pm f_\kappa)|\leq C \frac{f_\kappa^2}{r^3}\) provided \(C f_\kappa\leq r\). Here, we are writing the minimal surface equation for a normal graph over $M_{\on{BDG}}$ by $\cL_{M_{\on{BDG}}}f+E_{\on{BDG}}(f)=0$. By Lemma~\ref{lem:comparison-geometry} we may increase $R_0$ so that $Cr^{-1}|\mathfrak w|<\frac{\ve_0}{16}$, and we may choose $C_0>0$ sufficiently large so that $|\mathfrak w|\leq f_0$ on  $\{|z|=\mu r,\ \rho\geq R_0\}\cup \{|z|\geq\mu r,\ \rho= R_0\}$.

By Lemma~\ref{lem:comparison-geometry}, we have \( \frac{|\mathfrak w|}{F_a\,\rho^2}\leq C\frac{r^{\varepsilon}_0(1+\rho)}{\rho^2}\to 0\) as $\rho\to\infty$. In particular, there exists the least $\kappa\geq 0$ such that $|\mathfrak{w}|\leq f_{\kappa}$ on $\{|z|\geq \mu r,\,\rho\geq R_0\}$. If $\kappa>0$, then there exists a point in $\{|z|>\mu r,\,\rho>R_0\}$ which either $f_\kappa$ touches $\mathfrak w$ from above or $-f_\kappa$ touches $\mathfrak w$ from below. In either case, the minimal surface equation over $M_{\on{BDG}}$ gives
\[
0\leq\cL_{M_{\on{BDG}}}f_\kappa
       +C\frac{f_\kappa^2}{r^3}
 \leq\frac{r^{a-2}\,f_{\kappa}}{F_a}\Big(-\frac{\ve_0}{16}+C\,\frac{|\mathfrak{w}|}{r}\Big)<0.
\]
Here, we are using $F_a\leq C\,r^a$. Hence, we must have $\kappa=0$ and $|\mathfrak w|\leq f_0$. From this, the assertion follows.
\end{proof}
\begin{lemma}\label{lem:comparison-improvement}
    There exists $a_2\in\bR$ such that $r^{-\gamma_0}w(r\omega,0)\to a_2$ uniformly in $\omega\in\Sigma$ as $r\to\infty$. Outside a compact set, $M+a_2\frac{\p}{\p z}$ is a normal graph over $M_{\on{BDG}}$ with normal graph function $\widetilde{\mathfrak w}$ satisfying
\(
 |x|^{-\gamma_0}|\tilde {\mathfrak w}(x,z)|
 \leq C(1+\rho)^{\frac{1+\gamma_0}{4(1-\gamma_0)}}
\)
on $M_{\text{\rm BDG}}$.
\end{lemma}
\begin{proof}
    Fix $\mu>0$ sufficient large from Lemma \ref{lem:comparison-barrier}. Subtracting the expansions of $w$ and $w_{\on{BDG}}$ in Proposition~\ref{prop:sharp-asymptotics} and applying Lemma~\ref{lem:comparison-geometry}, we obtain
\(
 |x|^{-\gamma_0}|\mathfrak w(x,z)|
 \leq C\,\rho^{\frac1{2}-2\ve_0}
\)
on $ M_{\on{BDG}}\cap \{|z|\leq\mu|x|\}$ provided $\rho$ is sufficiently large. Since $r$ is comparable to $\rho$ on $\{|z|=\mu r\}$, Lemma~\ref{lem:comparison-barrier} with $p=\frac{1}{2}$ implies $|\mathfrak w|\leq Cr^{\gamma_0-\varepsilon_0}\rho^{\frac{1}{2}}$ on $M_{\on{BDG}}\cap \{|z|\geq\mu r\}$ outside a compact subset. Consequently, we have $r^{-\gamma_0}|\mathfrak w|\leq C\rho^{\frac{1}{2}}$ outside a compact set of $M_{\rm BDG}$. Lemma \ref{lem:comparison-geometry} and the interior estimate for the difference of two solutions to the minimal surface equation gives
\[
\sum_{j=0}^{2}r^j\big|(D^{\mathbf C})^j(w-w_{\rm BDG})\big|
\leq C(1+\rho)^{1/2}r^{\gamma_0}
\]
on $\{r>L(1+|z|)^{\frac{1}{1-\gamma_0}}\}$ after increasing $L$ if necessary.

 We write the minimal surface equation over $\mathbf C$ as $\cL_{\mathbf C}w+E(w)=0$. Using Proposition~\ref{prop:sharp-asymptotics} and Lemma~\ref{lem:comparison-reference}, we obtain that
\begin{align*}
 &|E(w)-E(w_{\on{BDG}})|\\
 &\leq\frac C{r^3}
 \Big(\sum_{k=0}^2 r^k\big(|(D^{\mathbf C})^kw|+|(D^{\mathbf C})^kw_{\on{BDG}}|\big)\Big)
 \sum_{k=0}^2 r^k|(D^{\mathbf C})^k(w-w_{\on{BDG}})|\\
 &\leq C(1+\rho)^{\frac32}r^{2\gamma_0-3}.
\end{align*}
Choose $\chi(r,z)=\zeta\big(R^{-1}r(1+z^2)^{-\frac1{2(1-\gamma_0)}}\big)$ as in Proposition~\ref{prop:away-from-spine}, with $R>2L$ sufficiently large, and extend $\chi(w-w_{\on{BDG}})$ by zero. On the support of the derivatives of $\chi$, we have $r^{1-\gamma_0}\leq C(1+|z|)$ and $r|D^{\mathbf C}\chi|+r^2|(D^{\mathbf C})^2\chi|\leq C$. It follows that $|\chi(w-w_{\on{BDG}})|\leq C(1+\rho)^{\frac12}r^{\gamma_0}$ and $|\cL_{\mathbf C}(\chi(w-w_{\on{BDG}}))|\leq C(1+\rho)^{\frac32}r^{2\gamma_0-3}$. Proposition~\ref{prop:direct-potential-constant}(\ref{direct-potential-constant-estimate}) implies there exists some $a_2\in\bR$ such that
\[
 |r^{-\gamma_0}(w(r\omega,z)-w_{\on{BDG}}(r,z))-a_2| \leq \frac Cr(1+\rho)^{\frac12+\frac1{1-\gamma_0}}
\]
on $\{r>L(1+|z|)^{\frac1{1-\gamma_0}}\}$, after increasing $L$ if necessary. At $z=0$ we have $w_{\on{BDG}}(r,0)=0$. Hence
\[
 \sup_{\omega\in\Sigma}\big|r^{-\gamma_0}w(r\omega,0)-a_2\big| \leq \frac Cr(1+r)^{\frac12+\frac1{1-\gamma_0}}\to0.
\]
Next, the normal graph function representing $M+a_2\frac{\p}{\p z}$ is given by $w(r\omega,z-a_2)$. For $|z|\leq 2\mu r$ and $r$ sufficiently large, the estimate of $|r^{-\gamma_0}\frac{\p w}{\p z}-1|$ in Proposition \ref{prop:sharp-asymptotics} gives $|r^{-\gamma_0}(w(r\omega,z-a_2)-w(r\omega,z))+a_2|\leq C\,r^{-1+\frac{1}{1-\gamma_0}}$. We then conclude that $|w(r\omega,z-a_2)-w_{\on{BDG}}(r,z)|\leq C\,r^{\gamma_0-2\ve_0}$ for $|z|\leq 2\mu r$ and $r$ sufficiently large. Lemma \ref{lem:comparison-geometry} implies that outside a compact subset, $M+a_2\frac{\p}{\p z}$ is a normal graph over $M_{\on{BDG}}$ for some function $\tilde{\mathfrak{w}}(x,z)$ with $|\tilde{\mathfrak{w}}(x,z)|\leq C\,r^{\gamma_0-\ve_0}\,\rho^{-\ve_0}$ on $M_{\on{BDG}}\cap\{|z|\leq \mu\,|x|\}$. Applying Lemma \ref{lem:comparison-barrier} with $p=-\ve_0$ gives $r^{-\gamma_0}|\tilde{\mathfrak w}|\leq C\,r^{-\ve_0}\,\rho^{-\ve_0}$ on $M_{\on{BDG}}\cap \{|z|\geq \mu |x|\}$ outside a compact subset. This completes the proof.
\end{proof}
We can now complete the proof of Theorem \ref{main}. Let $a_1$ be the limit in Lemma~\ref{lem:comparison-improvement}. We claim that $u+a_2=u_{\on{BDG}}$. For $|y|$ sufficiently large, we can write $(y,u(y)+a_2)=(x,z)+\tilde{\mathfrak{w}}(x,z)\,\nu_{M_{\on{BDG}}}(x,z)$ with $z=u_{\on{BDG}}(x)$. In particular, we have $|x-y|\leq |\tilde{\mathfrak{w}}(x,z)|<1$. Applying Proposition~\ref{s-simon}(\ref{s-simon-growth}) with $\ve=\frac{\ve_0}{2}$ now gives 
\[
|u(y)+a_1-u_{\on{BDG}}(y)|\leq (1+\sup_{B_1(x)}|\gd^{\bR^{2m}}u_{\on{BDG}}|)\cdot|\tilde{\mathfrak{w}}(x,z)|\leq C|x|^{-\frac{\ve_0}{2}}.
\]
Hence, the comparison principle implies $\sup_{B_R}|u+a_2-u_{\on{BDG}}|\leq \sup_{\p B_R}|u+a_2-u_{\on{BDG}}|\to 0$ as $R\to\infty$. This completes the proof.

\bibliographystyle{plain}
\bibliography{bdg-references}

\end{document}